\documentclass{article}
\usepackage{float}   % 导言区
\usepackage[english]{babel}

\usepackage[letterpaper,top=2cm,bottom=2cm,left=3cm,right=3cm,marginparwidth=1.75cm]{geometry}

\usepackage{amsmath, amssymb, amsthm}
\usepackage{float}
\usepackage{graphicx}
\usepackage[colorlinks=true, allcolors=blue]{hyperref}
\usepackage{amscd}
\usepackage{xcolor}

\theoremstyle{plain}

\newtheorem{lemma}{Lemma}[section]
\newtheorem*{mainthm}{Main Theorem}
\newtheorem{proposition}{Proposition}[section]
\newtheorem{question}{Question}[section]
\newtheorem{theorem}{Theorem}[section]
\newtheorem{fact}{Fact}[section]

\theoremstyle{definition}

\newtheorem{definition}{Definition}[section]

\theoremstyle{remark}

\title{Classification of Genus-Two Spatial Surfaces via Spatial Graphs}
\author{\normalsize
SHANGJUN SHI, CHAO WANG, AND SAIJUN WANG}
\date{}

\begin{document}
\maketitle
\begingroup
\renewcommand{\thefootnote}{}


\footnotetext{The authors are supported by the National
Natural Science Foundation of China (NSFC),
grant Nos.~92356307, 12371067, and 12471065.}

\endgroup

\begin{abstract}
We establish a correspondence between embedded closed genus-two surfaces in \(S^3\) and certain spatial graphs. Using the characteristic invariant and the $O$-presentation, we give a classification of genus-two spatial surfaces in terms of spatial graphs.
\end{abstract}

\section{Introduction}

Classifying submanifolds of $S^3$ up to ambient isotopy is a basic problem, with knots and Heegaard surfaces as classical examples. In particular, knot theory has established a fairly complete theoretical framework, while Heegaard surfaces of a fixed genus in $S^3$ are unique up to isotopy~\cite{Waldhausen1968HeegaardZerlegungenD3}.

We study the classification problem for embedded connected closed surfaces in $S^3$; such a surface is called a \emph{spatial surface}. Compared with knots, spatial surfaces are much less understood. Although several approaches have been developed to study surfaces in $S^3$, a general classification theory for spatial surfaces has not yet been established. Early work introduced basic notions such as connected sums and complexity for spatial surfaces~\cite{1975OSuzukiPrime, 1974SuzukiComplexity}; more recently, researchers have increasingly drawn on the well-established tools of knot theory, exploring the classification problem from algebraic (e.g., group-theoretic), quantum-topological, and algorithmic perspectives~\cite{BPW21, Kurihara2020Quan, Baroni2023ClassificationOG}.

One of the main difficulties is the lack of an effective description of spatial surfaces. For knots, a projection diagram provides a natural combinatorial representation. However, no analogous graphical description is available for arbitrary surfaces embedded in $S^3$. This motivates the search for suitable objects that can encode spatial surfaces in a combinatorial way.

Throughout this paper, we work in the piecewise linear category.

We recall some standard terminology for spatial graphs. A \emph{spatial graph} is the image of a connected finite graph under an embedding into $S^3$. Two spatial graphs are said to be \emph{equivalent} if there is an ambient isotopy of $S^3$ carrying one to the other. A spatial graph $G$ is said to be \emph{planar} if there exists an embedded sphere $S^2 \subset S^3$ such that $G \subset S^2$; otherwise, it is called \emph{non-planar}.

\begin{figure}[H]
    \centering
    \includegraphics[width=1\linewidth]{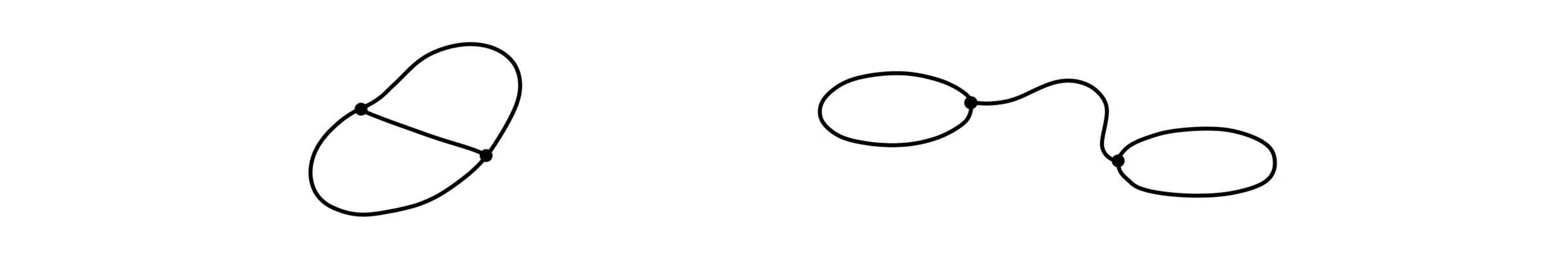}
    \caption{A theta graph and a handcuff graph}
    \label{fig:2_1_theta_handcuff}
\end{figure}

A spatial graph $G$ is called a \emph{theta graph} if it is an embedding of the graph shown on the left of Figure~\ref{fig:2_1_theta_handcuff}, and a \emph{handcuff graph} if it is an embedding of the graph shown on the right. A theta graph or handcuff graph $G$ is said to be \emph{trivial} if it is planar, and \emph{nontrivial} otherwise.

These two classes are the simplest spatial graphs that are not knots and have been extensively studied, with work on their invariants~\cite{Kauffman1993InvariantsOT, Kanenobu1997VassilievtypeIO, Huh2002CURVEPA} and on their tabulation in analogy with knot tables~\cite{Moriuchi}, among others.

In the low-genus cases, spatial surfaces exhibit a close connection with spatial graphs. Specifically, a genus-zero spatial surface can be regarded as a point, and a genus-one spatial surface is isotopic to the boundary of a tubular neighborhood of
a knot; hence genus-one spatial surfaces are naturally related to knots. This naturally raises the following question:

\begin{question}
   Can higher-genus spatial surfaces be characterized by spatial graphs?
\end{question}

For genus-two spatial surfaces, we give an affirmative answer to this question. Our approach is based on two constructions. The first is a characteristic invariant. Let $F$ be a spatial surface. Then $F$ separates $S^3$ into two compact $3$-manifolds, denoted by $X_1$ and $X_2$. Intuitively, for each $i$, the invariant  $\operatorname{ch}(X_i)$ is the multiset of genera of the closed surfaces obtained by compressing $\partial X_i$ into $X_i$ as much as possible, with sphere components capped off by 3-balls; the characteristic invariant of $F$ is then $\operatorname{Ch}(F) = \{\operatorname{ch}(X_1), \operatorname{ch}(X_2)\}$. See Definition~\ref{def:char_inv} for the precise definition. This invariant provides a classification of the possible topological types of  spatial surfaces.

The second is a graphical representation, called the \emph{$O$-presentation}, which encodes genus-two spatial surfaces by $O$-spatial graphs together with knots. We first define $O$-spatial graphs and then describe the construction of spatial surfaces from these graphs together with knots.

\begin{figure}[H]
    \centering
     \includegraphics[width=1\linewidth]{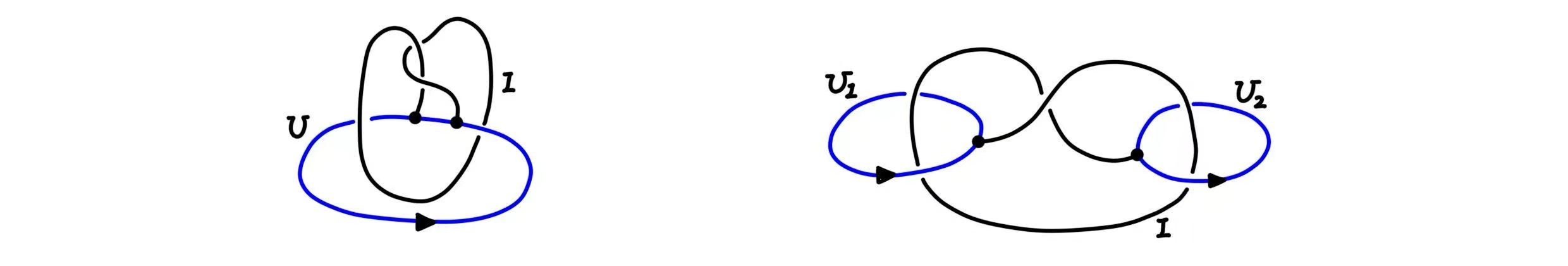}
    \caption{$O$-theta graph and $O$-handcuff graph} 
    \label{fig:4_1_Ohandcuff_and_Otheta}
\end{figure}

\begin{definition}
An \emph{$O$-spatial graph} is a spatial graph of one of
the following two types.
\begin{itemize}
    \item An \emph{$O$-theta graph} $\theta_U$ is a theta
    graph $\theta$ with a distinguished oriented cycle $U$
    that is an unknot. We call $U$ the \emph{$O$-part}
    of $\theta_U$. 

    \item An \emph{$O$-handcuff graph} $\phi_{U_1,U_2}$
is a handcuff graph $\phi$ whose two loops form an
ordered, oriented trivial two-component link.
We call $(U_1,U_2)$ the \emph{$O$-pair}
of $\phi_{U_1,U_2}$. 
\end{itemize}
When there is no confusion, we simply write $\theta$ and
$\phi$ for $\theta_U$ and $\phi_{U_1,U_2}$, respectively. In either case, the remaining edge $I$ is called
the \emph{arc part}, as shown in Figure~\ref{fig:4_1_Ohandcuff_and_Otheta}. We denote the trivial $O$-theta graph
by $\theta_0$ and the trivial $O$-handcuff graph by
$\phi_0$.
\end{definition}

Two $O$-spatial graphs are said to be \emph{equivalent}
if there exists an ambient isotopy of $S^3$ carrying one
to the other while preserving the orientation of the
$O$-part in the theta case and both the order and the
orientations of the two loops in the handcuff case.

Throughout this paper, we consider $O$-spatial graphs
up to equivalence.

Different $O$-theta graphs may have homeomorphic exteriors. To simplify the description, we introduce the following equivalence relation.

\begin{figure}[H]
    \centering
    \includegraphics[width=1\linewidth]{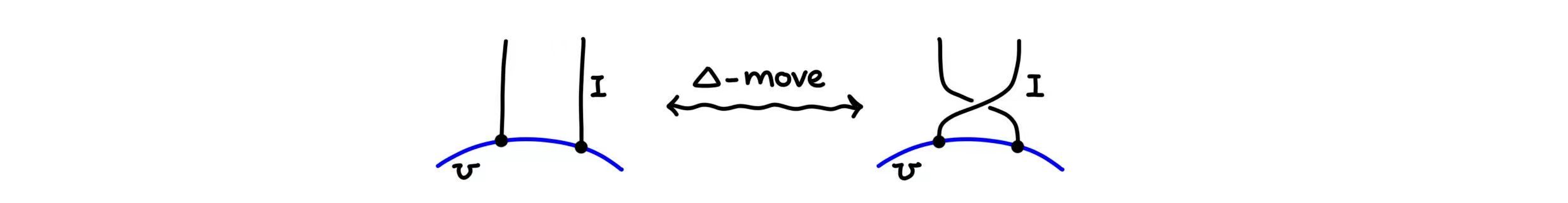}
    \caption{A local $\Delta$-move on an $O$-theta graph}
    \label{fig:4_2_Delta_equivalence}
\end{figure}

Let $\theta$ and $\theta'$ be two $O$-theta graphs. If $\theta$ and $\theta'$ differ by a local move as shown in Figure~\ref{fig:4_2_Delta_equivalence}, then $\theta$ and $\theta'$ are said to differ by a \emph{$\Delta$-move}. If there exists a finite sequence of $\Delta$-moves transforming $\theta$ into $\theta'$, then $\theta$ and $\theta'$ are called \emph{$\Delta$-equivalent}, denoted by $\theta \stackrel{\Delta}{\sim} \theta'$.

Let $\phi_{U_1,U_2}$ and $\phi'_{U'_1,U'_2}$ be two $O$-handcuff graphs. If there exists an orientation-preserving homeomorphism $h: S^3 \to S^3$ such that $h(U_1) = U'_2$, $h(U_2) = U'_1$, $h$ preserves the orientations on the $U_i$, and $h(\phi) = \phi'$, then $\phi$ and $\phi'$ are said to be \emph{symmetric}, denoted by $\phi \stackrel{S}{\sim} \phi'$.

By the above definition, we have the following lemma.

\begin{lemma}
Let $G$ and $G'$ be two $O$-spatial graphs. If $G \stackrel{\Delta}{\sim} G'$ or $G \stackrel{S}{\sim} G'$, then $G$ and $G'$ have
homeomorphic exteriors.
\end{lemma}

We now introduce the $O$-presentation for genus-two spatial surfaces.

\begin{figure}[H]
    \centering
    \includegraphics[width=1\linewidth]{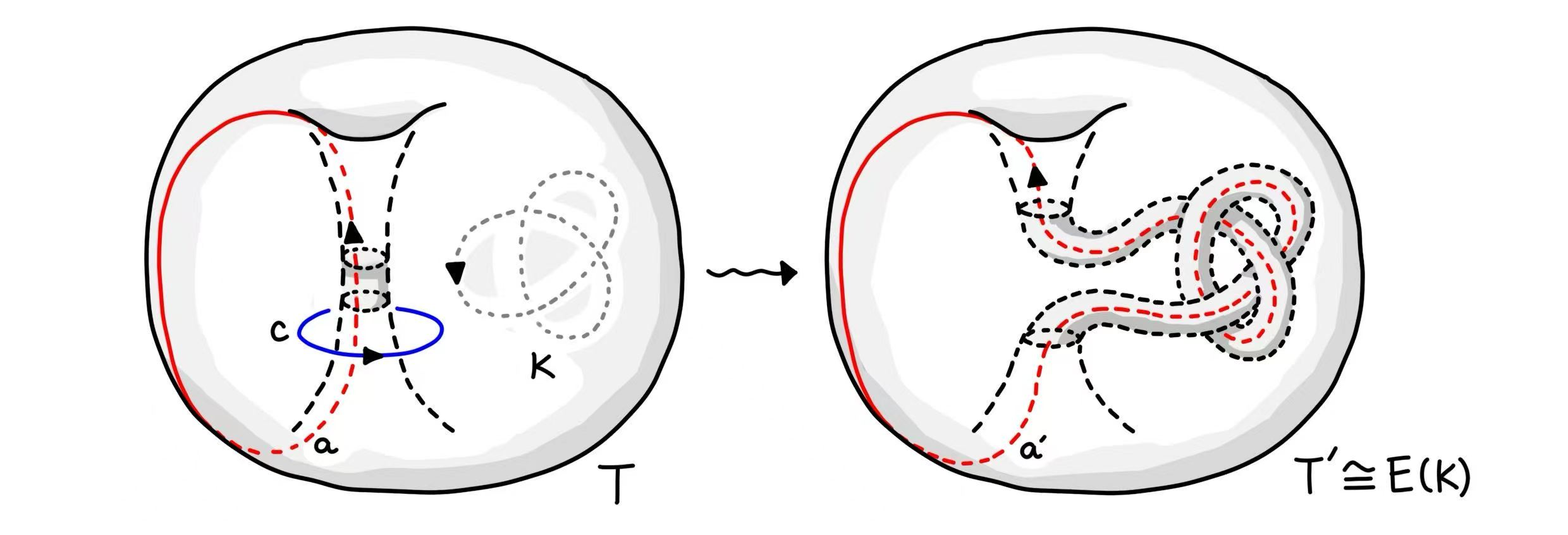}
    \caption{A $K$-type knotting operation along $(T,c)$}
    \label{fig:4_3_twist_with_K}
\end{figure}

Let $T$ be a trivially embedded solid torus in $S^3$, and let
$c\subset T$ be an oriented core curve of $T$. Let $a$ be a meridian
curve of $T$ with an orientation satisfying $\operatorname{Link}(a,c)=+1$. Let $D$ be a meridian disk of $S^3\setminus \operatorname{Int}(T)$, and let $K$ be an oriented knot. Orient the $I$-factor of $D \times I$ compatibly with $a$. A knotting operation of type $K$ is performed by knotting the product region $D \times I$ according to $K$, analogous to taking the connected sum with an oriented knot. In doing so, we require that the image $a'$ of $a$
be the preferred longitude of $K$. After this operation, the resulting manifold $T'$ is homeomorphic to the exterior $E(K)$ of $K$, as shown in Figure~\ref{fig:4_3_twist_with_K}.

If a submanifold $X\subset S^3$ satisfies $X\cap \operatorname{Int}(T)=\emptyset$, the above procedure is called a \emph{$K$-type knotting operation} on $X$ along $(T,c)$.

In particular, the knotting operation induces an
orientation-preserving homeomorphism
$j:S^3\setminus\operatorname{Int}(T)\to N(K)$
sending the meridian and preferred longitude of $c$
to the preferred longitude and meridian of $K$,
respectively.

\begin{figure}[H]
    \centering
    \includegraphics[width=0.6\linewidth]{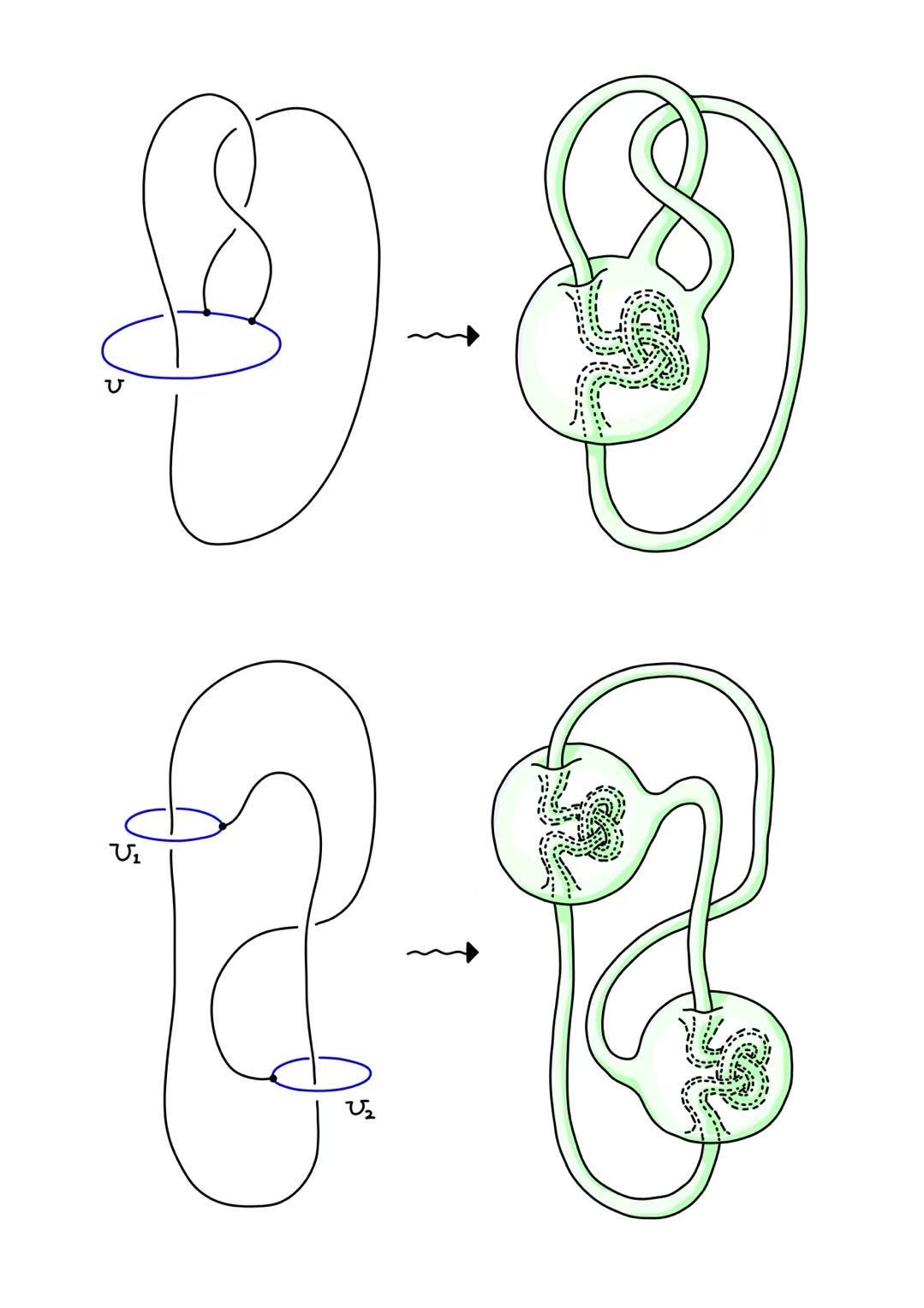}
    \caption{The $O$-presentation for genus-two spatial surfaces}
    \label{fig:4_4_O_presentations.jpg}
\end{figure}

Based on the above construction, we introduce the $O$-presentation for genus-two spatial surfaces, as illustrated in Figure~\ref{fig:4_4_O_presentations.jpg}.

\begin{definition}
For an $O$-spatial graph $G$, take $F_0=\partial N(G)$ and choose pairwise disjoint regular neighborhoods of
the distinguished circles in
$\operatorname{Int}N(G)$. There are two types of
\emph{$O$-presentations}.

\begin{itemize}
    \item For $G=\theta_U$, apply the $K$-type operation
    along $(N(U),U)$ to $F_0$. The resulting surface has
    \emph{$O$-presentation} $O_{\theta_U;K}$.

    \item For $G=\phi_{U_1,U_2}$, apply the $K_i$-type
    operation along $(N(U_i),U_i)$ to $F_0$ for $i=1,2$.
    The resulting surface has \emph{$O$-presentation}
    $O_{\phi_{U_1,U_2};K_1,K_2}$.
\end{itemize}
\end{definition}

The following lemma, proved in Section~\ref{sec:main-proof},
shows that the construction of a spatial surface from an
$O$-presentation is well defined up to ambient isotopy.

\begin{lemma}\label{lem:equivalent-O-graphs}
Suppose that two $O$-presentations have equivalent
$O$-spatial graphs and that the knots assigned to
corresponding distinguished circles are isotopic as
oriented knots. Then the surfaces they represent are
ambiently isotopic.
\end{lemma}

An $O$-theta presentation $O_{\theta_U;K}$ is called
\emph{reducible} if either $K$ is trivial or
$\theta_U\overset{\Delta}{\sim}\theta_0\#_I K'$
for some knot $K'$. Here $\theta_0\#_I K'$ denotes the
connected sum of the trivial $O$-theta graph $\theta_0$
with $K'$ along its arc part.
An $O$-handcuff presentation
$O_{\phi_{U_1,U_2};K_1,K_2}$ is called \emph{reducible}
if at least one of $\phi_{U_1,U_2}$, $K_1$, and $K_2$
is trivial.
All other $O$-presentations are called \emph{irreducible}.

Let $\overline{K}$ denote the knot $K$ with the opposite orientation, and similarly for $U$. Reversing the orientations of $U$ and $K$ simultaneously leaves the knotting operation unchanged. Thus, $O_{\theta_U;K}=O_{\theta_{\overline{U}};\overline{K}}$. Similarly, for an $O$-handcuff presentation, we have
\[
O_{\phi_{U_1,U_2};K_1,K_2}
= O_{\phi_{\overline{U}_1,U_2};\overline{K}_1,K_2}
= O_{\phi_{U_1,\overline{U}_2};K_1,\overline{K}_2}
= O_{\phi_{\overline{U}_1,\overline{U}_2};\overline{K}_1,\overline{K}_2}.
\]
Throughout this paper, we do not distinguish presentations related by such orientation reversals.

Subject to the above convention, we define the following
relations on $O$-presentations.

Two $O$-theta presentations $O_{\theta_U;K}$ and
$O_{\theta'_{U'};K'}$ are said to be
\emph{$\Delta$-equivalent} if
$\theta_U\overset{\Delta}{\sim}\theta'_{U'}$
and $K$ and $K'$ are isotopic as oriented knots.

Two $O$-handcuff presentations $O_{\phi_{U_1,U_2};K_1,K_2}$
and $O_{\phi'_{U'_1,U'_2};K'_1,K'_2}$ are said to be
\emph{symmetric} if
$\phi_{U_1,U_2}\overset{S}{\sim}\phi'_{U'_1,U'_2}$
and $K_1$ and $K_2$ are isotopic as oriented knots to
$K'_2$ and $K'_1$, respectively.

Our main result is stated as follows:

\begin{mainthm}
    Every genus-two spatial surface in $S^3$ belongs to exactly one row of Table~\ref{tab:genus2}. Two such surfaces are ambiently isotopic if and only if they belong to the same row and their classifying data agree.

\begin{table}[htbp]
\centering
\small
\setlength{\arrayrulewidth}{0.45pt}
\setlength{\tabcolsep}{6pt}
\renewcommand{\arraystretch}{1.4}
\begin{tabular}{|c|c|c|c|}
\hline
Case & $\operatorname{Ch}(F)$ & Description of $F$ & Classifying data \\
\hline
1 & $\{\emptyset,\emptyset\}$ & Heegaard surface & One isotopy class \\
\hline
2 & $\{\emptyset,\{2\}\}$ & $\partial B$ & Ambient isotopy class of $B$ \\
\hline
3 & $\{\emptyset,\{1\}\}$ & $O_{\theta_0;K}$ & Unoriented knot type of $K$ \\
\hline
4 & $\{\emptyset,\{1,1\}\}$ & $O_{\phi_0;K_1,K_2}$ & Unordered pair $\{K_1,K_2\}$ \\
\hline
5 & $\{\{1\},\{1\}\}$ & $O_{\theta_0\#_I K';K}$ & Unordered pair $\{K,K'\}$ \\
\hline
6 & $\{\{1\},\{2\}\}$ & Irreducible $O_{\theta_U;K}$ & Presentation up to $\Delta$-equivalence \\
\hline
7 & $\{\{1,1\},\{2\}\}$ & Irreducible $O_{\phi_{U_1,U_2};K_1,K_2}$ & Presentation up to symmetry \\
\hline
\end{tabular}
\caption{Classification of genus-two spatial surfaces}
\label{tab:genus2}
\end{table}

Here $B$ is a genus-two handlebody with boundary-irreducible exterior. All knots in the table are nontrivial. In Cases~3--5, the knots are considered up to ambient
isotopy as unoriented knots. In Cases~4 and~5, the pairs
of knot types are unordered and repetitions are allowed.
In Cases~6 and~7, the corresponding knots are considered
up to ambient isotopy as oriented knots, subject to the
orientation convention above.

\end{mainthm}

\begin{figure}[H]
    \centering
    \includegraphics[width=0.8\linewidth]{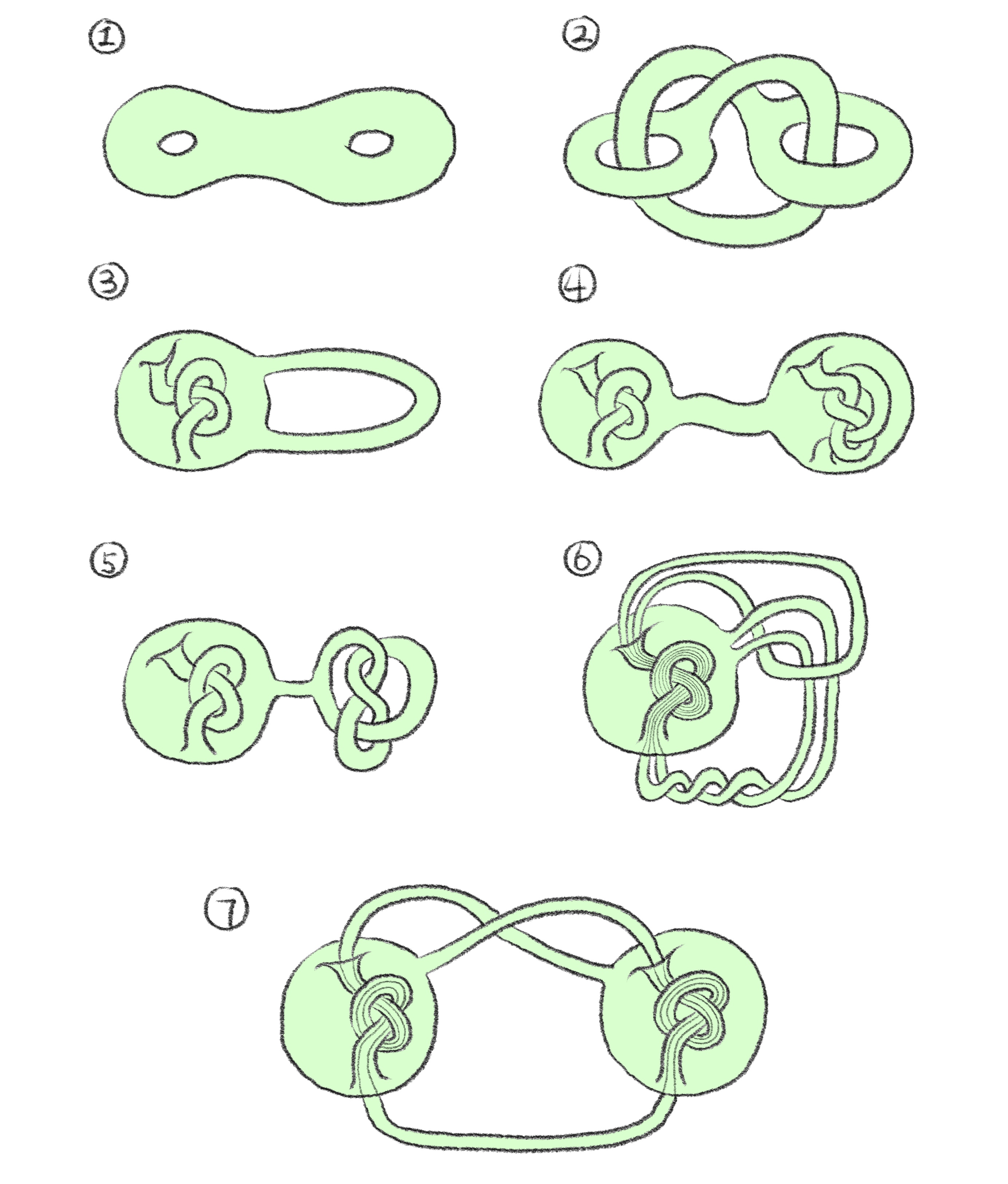}
    \caption{Classification of genus-two spatial surfaces}
    \label{fig:1_classify_of_surfaces}
\end{figure}

The paper is organized as follows: Section~\ref{sec:char} defines the characteristic invariant for spatial surfaces. Section~\ref{sec:disk} defines $O$-compression bodies and their minimal disk structures and characterizes those of complexity $0$. Section~\ref{sec:twist} classifies genus-two twist surfaces in terms of spatial graphs. Section~\ref{sec:main-proof} completes the proof of the main theorem.

\subsection{Notation}
We use $\cong$ to denote the relation of being homeomorphic. For a space $X$ and a subset $A \subset X$, we denote the complement of $A$ in $X$ by $X \setminus A$,  the interior of $A$ by $\operatorname{Int}A$, a regular neighborhood of $A$ in $X$ by $N(A)$, and the closure of the complement of $N(A)$ in $X$ by $E(A) := \overline{X \setminus N(A)}$. Let $M$ and $N$ be compact $3$-manifolds with boundary. An embedding $f: (M,\partial M) \to (N,\partial N)$ is said to be \emph{proper} if $f^{-1}(\partial N) = \partial M$.

For one-dimensional manifolds, we adopt the following standard notation: let $I$ denote the closed unit interval $[0,1]$, and let $S^1$ denote the circle.

All surfaces appearing in this paper are compact. Let $\Sigma_{g,b}$ denote a compact orientable surface of genus $g$ with $b$ boundary components. When $b = 0$, we simply write $\Sigma_g$ (i.e., the closed surface of genus $g$). In particular, we shall use the following specific notation and terminology: $\Sigma_{0,0}$ is called a sphere, denoted by $S^2$; $\Sigma_{1,0}$ is called a torus, denoted by $T^2$; $\Sigma_{0,1}$ is called a disk; $\Sigma_{0,2}$ is called an annulus; and $\Sigma_{0,3}$ is called a pair of pants. Moreover, for a compact surface $F$, we denote its genus by $g(F)$.

\medskip
\noindent\textbf{AI declaration.}
AI tools were used for language editing and reference checking. The authors take full responsibility
for the entire content of this paper.

\section{Characteristic Invariant and Twist Surfaces}\label{sec:char}

In this section, we introduce the characteristic invariant $\operatorname{Ch}(F)$ of a spatial surface $F$ and define a special class of spatial surfaces called twist surfaces.

A connected 3-manifold obtained from a 3-ball $B^3$ by attaching a finite number of 1-handles along disjoint disks in its boundary is called a \emph{handlebody}. Let $F = \bigsqcup_{i=1}^n F_i$, where each $F_i$ is a closed orientable surface of genus at least $1$. A connected 3-manifold $H$ obtained from $F \times I$ by attaching a finite number of 1-handles along disjoint disks in the boundary $F \times \{1\}$ is called a \emph{compression body}. In particular, handlebodies may be regarded as a special class of compression bodies. We call $\partial_- H := F \times \{0\}$ the \emph{negative boundary} and $\partial_+ H := \partial H \setminus \partial_- H$ the \emph{positive boundary} (if $H$ is a handlebody, then $\partial_-H = \emptyset$).

The following theorem is due to Bonahon~\cite[Theorem~2.1]{Bonahon1983CobordismOA}.

\begin{theorem}
\label{thm:char_comp_body_uniqueness}
   Let $M$ be a compact irreducible 3-manifold with nonempty connected boundary. Then there exists a compression body $H \subset M$, unique up to isotopy, such that $\partial_+ H=\partial M$ and $\overline{M \setminus H}$ is boundary-irreducible.
\end{theorem}

We call $H$ the \emph{characteristic compression body} of $M$.

Let $F$ be a spatial surface. The exterior $E(F)=S^3\setminus\operatorname{Int}N(F)$ consists of two compact 3-manifolds, denoted by $X_1$ and $X_2$. By Theorem~\ref{thm:char_comp_body_uniqueness}, for each $X_i$, there is a characteristic compression body unique up to isotopy; denote it by $\mathcal{H}_i$. Suppose $\partial_- \mathcal{H}_i = F_i^1 \cup \cdots \cup F_i^{n_i}$,
where $\partial_- \mathcal{H}_i$ is allowed to be empty. 

\begin{definition}\label{def:char_inv}
   For $i=1,2$, define
\[
\operatorname{ch}(X_i)=\{g(F_i^1),\ldots,g(F_i^{n_i})\}.
\]
The \emph{characteristic invariant} of $F$ is defined as
\[\operatorname{Ch}(F)=\{\operatorname{ch}(X_1),\operatorname{ch}(X_2)\}.
\]
\end{definition}

The definition of the characteristic invariant immediately gives the following facts.

\begin{fact}
    
    \begin{enumerate}
       \item If $\operatorname{Ch}(F) = \{\emptyset, \emptyset\}$, then $F$ is a Heegaard surface of $S^3$.
       \item If $\operatorname{Ch}(F) = \{\emptyset, \{g_1, g_2, \dots, g_n\}\}$, then $F$ is the boundary of some handlebody-knot.
       \item $\operatorname{Ch}(F)\ne\{\{g(F)\},\{g(F)\}\}$, since every closed surface of positive genus in $S^3$ is compressible and sphere components are discarded.
       \item If $F \cong S^2$, then $\operatorname{Ch}(F) = \{\emptyset, \emptyset\}$.
       \item If $F \cong T^2$, then the following hold: when $\operatorname{Ch}(F) = \{\emptyset, \emptyset\}$, there exists a trivial knot $U$ such that $F = \partial N(U)$; when $\operatorname{Ch}(F) = \{\emptyset, \{1\}\}$, there exists a nontrivial knot $K$ such that $F = \partial N(K)$. These are the only two possible cases, as shown in Table~\ref{tab:genus1}.
    \end{enumerate}
\end{fact}

\begin{table}[H]
\centering
\begin{tabular}{|c|c|c|}\hline
$\operatorname{ch}(X_1) \backslash \operatorname{ch}(X_2)$& $\varnothing$& $\{1\}$\\\hline
 $\varnothing$& $U$& $K$\\\hline
 $\{1\}$& -& $\emptyset$\\\hline\end{tabular}
\caption{Classification of genus-one spatial surfaces}
\label{tab:genus1}
\end{table}

We now introduce a special class of spatial surfaces, called twist surfaces.

\begin{definition}
Let $F$ be a spatial surface.

\begin{enumerate}
\item If
$\operatorname{Ch}(F)=\{\{g_1,g_2\},\{g(F)\}\}$, where $g_1+g_2=g(F)$, then $F$ is called a \emph{splittable twist surface}, or an
$s$-\emph{twist surface} for short.

\item If $\operatorname{Ch}(F)=\{\{g(F)-1\},\{g(F)\}\}$, then $F$ is called an \emph{unsplittable twist surface}, or a
$u$-\emph{twist surface} for short.
\end{enumerate}
\end{definition}
We call these two classes of surfaces \emph{twist surfaces}.

Intuitively, a twist surface is a surface in $S^3$ that is sufficiently twisted: one side is a boundary-irreducible 3-manifold, while the other side is boundary-reducible and admits a compressing disk of a specified type, unique up to isotopy. More precisely, for an $s$-twist surface, the boundary-reducible side has a unique separating compressing disk, as shown in Figure~\ref{fig:1_classify_of_surfaces}(7); for a $u$-twist surface, the boundary-reducible side has a unique nonseparating compressing disk, as shown in Figure~\ref{fig:1_classify_of_surfaces}(6). The uniqueness of the compressing disk is the key feature of twist surfaces.

\section{\texorpdfstring{$O$}{O}-Compression Bodies and their Disk Structure}\label{sec:disk}

This section introduces $O$-compression bodies and their disk structures,
which will be used in the classification of genus-two $u$-twist surfaces.
We define the complexity of an $O$-compression body and prove that its essential
exterior is boundary-reducible if and only if its complexity is zero.

\subsection{\texorpdfstring{$O$}{O}-Compression Bodies}

\begin{definition}
    
Let $\eta:\mathcal{H}\rightarrow S^3$ be an embedding, where $\mathcal{H}$
is a compression body. If $\eta(\partial_-\mathcal{H})$ bounds a trivially embedded solid torus $T$ in $\overline{S^3\setminus \eta(\mathcal{H})}$, then $\eta(\mathcal{H})$, equipped with a choice of orientation of the core of $T$, is called an \emph{$O$-compression body}. We denote its oriented core curve by $U$.
\end{definition}

If an essential curve $m\subset\eta(\partial_-\mathcal{H})$
bounds a disk in $T$, then $m$ is called a \emph{meridian curve} of
$\mathcal{H}$. The \emph{essential exterior} of $\mathcal{H}$ is defined by
$E_e(\mathcal{H}):=\overline{S^3\setminus (\mathcal{H}\cup T)}$. Two $O$-compression bodies $\eta(\mathcal{H})$ and $\eta(\mathcal{H}')$ are said to be \emph{equivalent} if there exists an ambient isotopy of $S^3$ carrying one to the other and preserving the orientations of their core curves. For simplicity, we
use $\mathcal{H}$, $\partial_-\mathcal{H}$, and $\partial_+\mathcal{H}$
to denote their images under $\eta$.

In the study of $O$-theta graphs, the structure of their regular
neighborhoods plays an important role. However, different
$O$-theta graphs have homeomorphic regular neighborhoods, and hence
cannot be distinguished by their associated $O$-compression bodies alone.
To record the additional information of an $O$-theta graph, we specify a
collection of curves on the boundary of an $O$-compression body and study
the resulting structure.

\begin{figure}[H]
    \centering
    \includegraphics[width=1\linewidth]{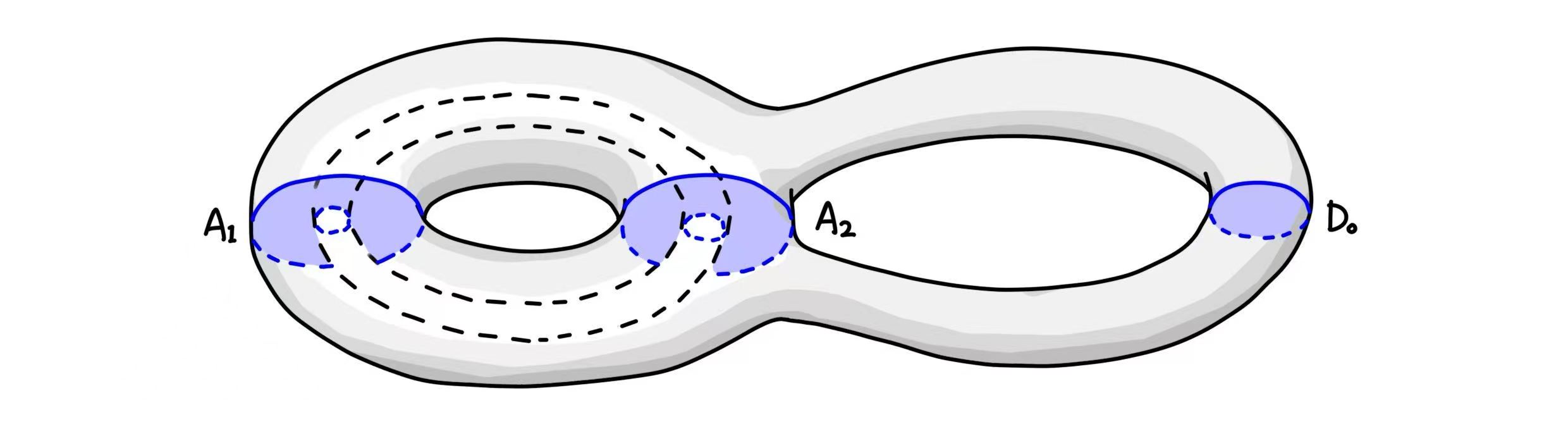}
    \caption{A marked $O$-compression body}
    \label{fig:5_1_mark_compression_body}
\end{figure}

\begin{definition}
    Let $\mathcal{H}$ be an $O$-compression body, and let
$\epsilon_0,\alpha_1,\alpha_2$ be three pairwise disjoint essential embedded closed curves
on $\partial_+\mathcal{H}$. Set
$\gamma=\epsilon_0\cup\alpha_1\cup\alpha_2$. If there are a properly embedded disk $D_0$ and two properly embedded annuli $A_1,A_2$ in
$\mathcal{H}$ satisfying the following conditions:

\begin{enumerate}
\item $\partial D_0=\epsilon_0$ and
$\partial A_i=\alpha_i\cup m_i$, where $m_i$ is a meridian curve of
$\mathcal{H}$;

\item $\overline{\partial_+\mathcal{H}\setminus N(\alpha_1\cup\alpha_2)}\cong \Sigma_{0,4}$,
\end{enumerate}

then the pair $(\mathcal{H},\gamma)$ is called a \emph{marked
$O$-compression body} with underlying $O$-compression body $\mathcal{H}$. The curve system
$\gamma$ is called the \emph{mark}. The disk $D_0$ is called the \emph{marked disk},
and the annuli $A_1$ and $A_2$ are called the \emph{marked annuli}. These three
surfaces are collectively called the \emph{marked surfaces}, as shown in
Figure~\ref{fig:5_1_mark_compression_body}.
Two marked $O$-compression bodies $(\mathcal H,\gamma)$ and
$(\mathcal H,\gamma')$ are said to be \emph{equivalent} if $\gamma$ and $\gamma'$ are
isotopic on $\partial_+\mathcal H$.
\end{definition}

It follows from the definition that a marked $O$-compression body and
its marked surfaces have the standard form shown in Figure~\ref{fig:5_1_mark_compression_body}. In this
standard form, $\partial_+\mathcal H\setminus\operatorname{Int} N(\gamma)$ consists of two
pairs of pants, denoted by $P_1$ and $P_2$. We call them the \emph{marked pants}
of $(\mathcal H,\gamma)$.

A fixed $O$-compression body may admit different marks. To relate these
different choices, we introduce the following transformation.

Let $(\mathcal H,\gamma)$ be a marked $O$-compression body, and let
$u_i\subset P_i$ $(i=1,2)$ be properly embedded arcs in the marked pants.
Write $\partial u_i=\{p_i,q_i\}$. Assume that
$p_1,p_2\in\epsilon_0$, $q_1\neq q_2$, and either
$q_1,q_2\in\alpha_1$ or $q_1,q_2\in\alpha_2$.
We can define a new mark as follows.

Let
$N_i=N(u_i\cup\epsilon_0)$ be a tubular neighborhood of
$u_i\cup\epsilon_0$ in $P_i$. Without loss of generality, assume that
$q_1,q_2\in\alpha_1$; the other case is analogous.

\begin{figure}[H]
    \centering
    \includegraphics[width=1\linewidth]{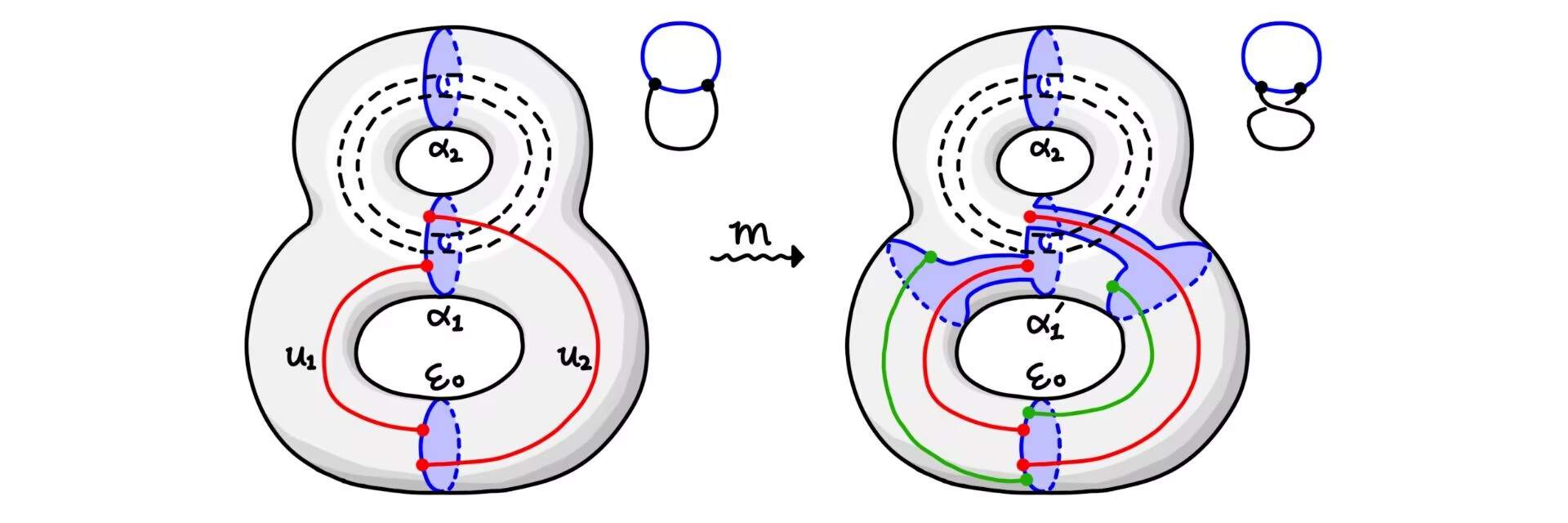}
    \caption{The $m$-transformation of a marked $O$-compression body}
    \label{fig:5_2_m_change}
\end{figure}

Define
\[
\alpha_1'
=
\bigl(\alpha_1\cup\partial(N_1\cup N_2)\bigr)
\setminus
\operatorname{Int}\bigl(\alpha_1\cap(N_1\cup N_2)\bigr).
\]
Let $\gamma'=\epsilon_0\cup\alpha_1'\cup\alpha_2$. Then
$(\mathcal H,\gamma')$ is again a marked $O$-compression body, as shown in Figure~\ref{fig:5_2_m_change}. We say that
$(\mathcal H,\gamma')$ is obtained from $(\mathcal H,\gamma)$ by an
\emph{$m$-transformation}.

By definition, an $m$-transformation is invertible. Its inverse is given by the $m$-transformation along
the two green arcs shown on the right in Figure~\ref{fig:5_2_m_change}. Hence finite sequences of $m$-transformations define an equivalence relation on the markings of a fixed $O$-compression body $\mathcal{H}$. If two marked $O$-compression bodies $(\mathcal{H}, \gamma')$ and $(\mathcal{H}, \gamma)$ can be transformed into each other by finitely many $m$-transformations, then they are said to be \emph{$m$-equivalent}, denoted by $(\mathcal{H}, \gamma) \overset{m}{\sim} (\mathcal{H}, \gamma')$. The following proposition shows that all marked $O$-compression bodies with the same underlying $O$-compression body are $m$-equivalent to one another.

\begin{proposition}
    \label{prop:m change}
   Let $\mathcal{H}$ be an $O$-compression body, and let $(\mathcal{H}, \gamma)$ and $(\mathcal{H}, \gamma')$ be two distinct marked $O$-compression bodies of $\mathcal{H}$. Then $(\mathcal{H}, \gamma) \overset{m}{\sim} (\mathcal{H}, \gamma')$.
\end{proposition}

\begin{proof}
  Since $\epsilon_0$ is unique in $\mathcal{H}$, we may assume, without loss of generality, that their marked disks are isotoped to the same position, and that the remaining parts of the mark intersect transversely and are in a position with the minimal number of intersection points. Cutting along the marked surfaces of $(\mathcal{H}, \gamma)$ yields the two cases shown in Figure~\ref{fig:5_3_two_marked_compression_body}, where the blue-green parts belong to the mark of $(\mathcal{H}, \gamma')$.

(1) The case on the left is impossible, since one boundary component of a marked annulus of $(\mathcal{H}, \gamma')$ would bound a disk in $T$.

(2) If the case on the right occurs, then one can always find two red arcs as shown in Figure~\ref{fig:5_3_two_marked_compression_body}. Performing an $m$-transformation on $(\mathcal{H}, \gamma)$ along these arcs yields a marked $O$-compression body $(\mathcal{H}, \gamma'')$. Since after the transformation the mark of $(\mathcal{H}, \gamma'')$ and the mark of $(\mathcal{H}, \gamma')$ have bigon parts, we can always carry out this operation to obtain a new marked $O$-compression body whose mark has fewer intersection points with the mark of $(\mathcal{H}, \gamma')$. When the number of intersection points is $0$, the two coincide, and hence $(\mathcal{H}, \gamma) \overset{m}{\sim} (\mathcal{H}, \gamma')$.  

\begin{figure}[H]
    \centering
    \includegraphics[width=1\linewidth]{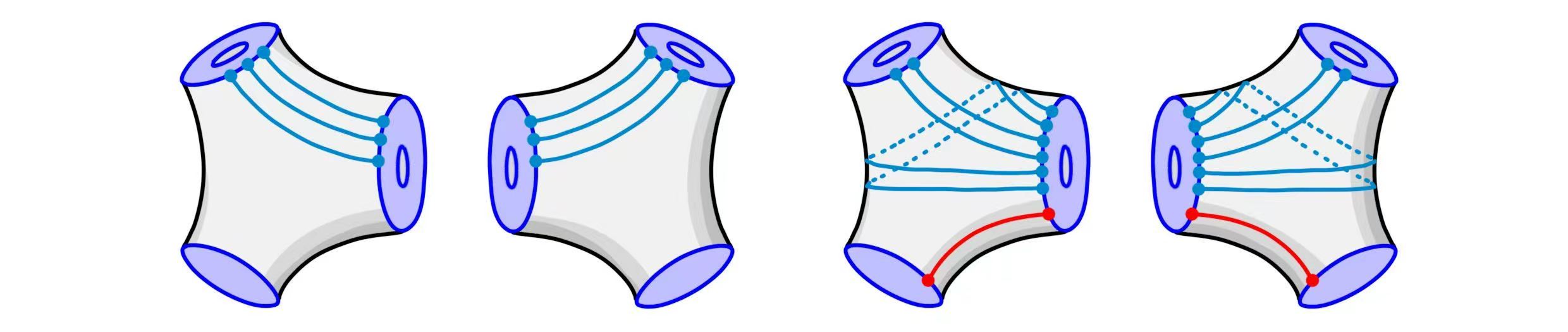}
    \caption{The intersection of the marks of two marked $O$-compression bodies}
    \label{fig:5_3_two_marked_compression_body}
\end{figure}

\end{proof}

\begin{figure}[H]
    \centering
    \includegraphics[width=0.8\linewidth]{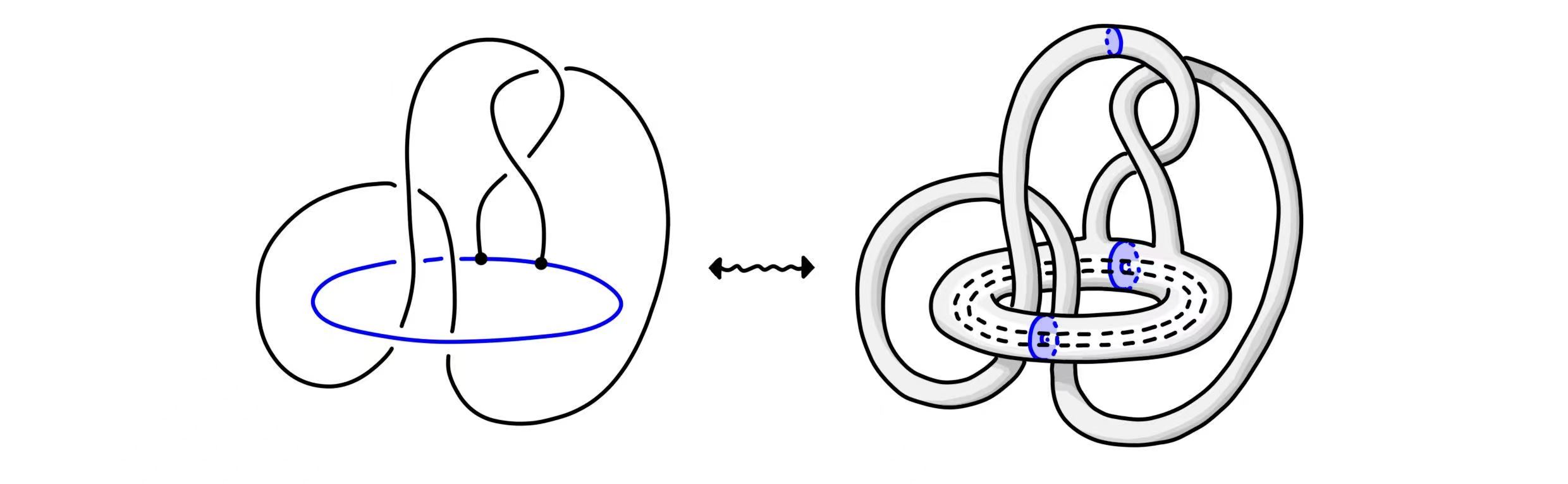}
    \caption{The one-to-one correspondence between $O$-theta graphs and marked $O$-compression bodies}
    \label{fig:5_4_O_theta_O_compression}
\end{figure}

We next establish a correspondence between $O$-theta graphs and marked $O$-compression bodies, and show that the two constructions are mutually inverse, as shown in Figure~\ref{fig:5_4_O_theta_O_compression}.

Let $\theta_U$ be an $O$-theta graph. We construct a marked $O$-compression body from $\theta$ as follows. Let $a_i$ ($i = 0, 1, 2$) be the three edges of $\theta$, with $a_0=I$ and $a_1\cup a_2=U$, and let $p_i \in a_i$ ($i = 0, 1, 2$) be interior points of these edges. Take a sufficiently small regular neighborhood $N(\theta)$ of $\theta$, together with the corresponding neighborhood disks $D_i$ ($i = 0, 1, 2$) at $p_i$. Set $\mathcal{H} = N(\theta) \setminus \operatorname{Int}N(U)$ and $\gamma = \partial D_0 \sqcup \partial D_1 \sqcup \partial D_2$. Then $(\mathcal{H}, \gamma)$ is a marked $O$-compression body, called the marked $O$-compression body corresponding to $\theta$.

Let $(\mathcal{H}, \gamma)$ be a marked $O$-compression body. We construct an $O$-theta spatial graph from $(\mathcal{H}, \gamma)$ as follows. Let $D_0$, $A_1$, and $A_2$ be its marked surfaces. Since the boundary component of each $A_i$ on $\partial T$ bounds a disk in $T$, filling in $T$ yields an embedded genus-two handlebody $H_2$ together with three nonseparating compressing disks $D_0$, $D_1$, and $D_2$, where $D_1$ and $D_2$ restrict to $A_1$ and $A_2$ on $\mathcal{H}$. Regarding $N(D_i)$ ($i = 0, 1, 2$) as edges and the two components of $H_2 \setminus \operatorname{Int} N(D_0 \cup D_1 \cup D_2)$ as vertices, we obtain a deformation retraction of $H_2$ onto an $O$-theta graph $\theta$, where $N(D_0)$ retracts to the arc part and the orientation of $U$ is preserved. We call $\theta$ the $O$-theta graph corresponding to $(\mathcal{H}, \gamma)$.

The two constructions are mutually inverse. An $m$-transformation between marked $O$-compression bodies corresponds to a $\Delta$-move on the associated $O$-theta graphs, as shown in Figure~\ref{fig:5_2_m_change}. We thus obtain the next result from Proposition~\ref{prop:m change}.

\begin{proposition}
\label{prop:Delta eq of O theta}
Let $\mathcal{H}$ be an $O$-compression body, and let $(\mathcal{H}, \gamma)$ and $(\mathcal{H}, \gamma')$ be two marked $O$-compression bodies of $\mathcal{H}$. Suppose their corresponding $O$-theta graphs are $\theta_1$ and $\theta_2$, respectively. Then $\theta_1 \overset{\Delta}{\sim} \theta_2$.
\end{proposition}

\subsection{Disk Structure}
The study of $O$-theta graphs can be reduced to that of marked
$O$-compression bodies, so the structure of the latter plays an
important role. We now introduce disk structures for $O$-compression
bodies.

\begin{figure}[H]
    \centering
    \includegraphics[width=1\linewidth]{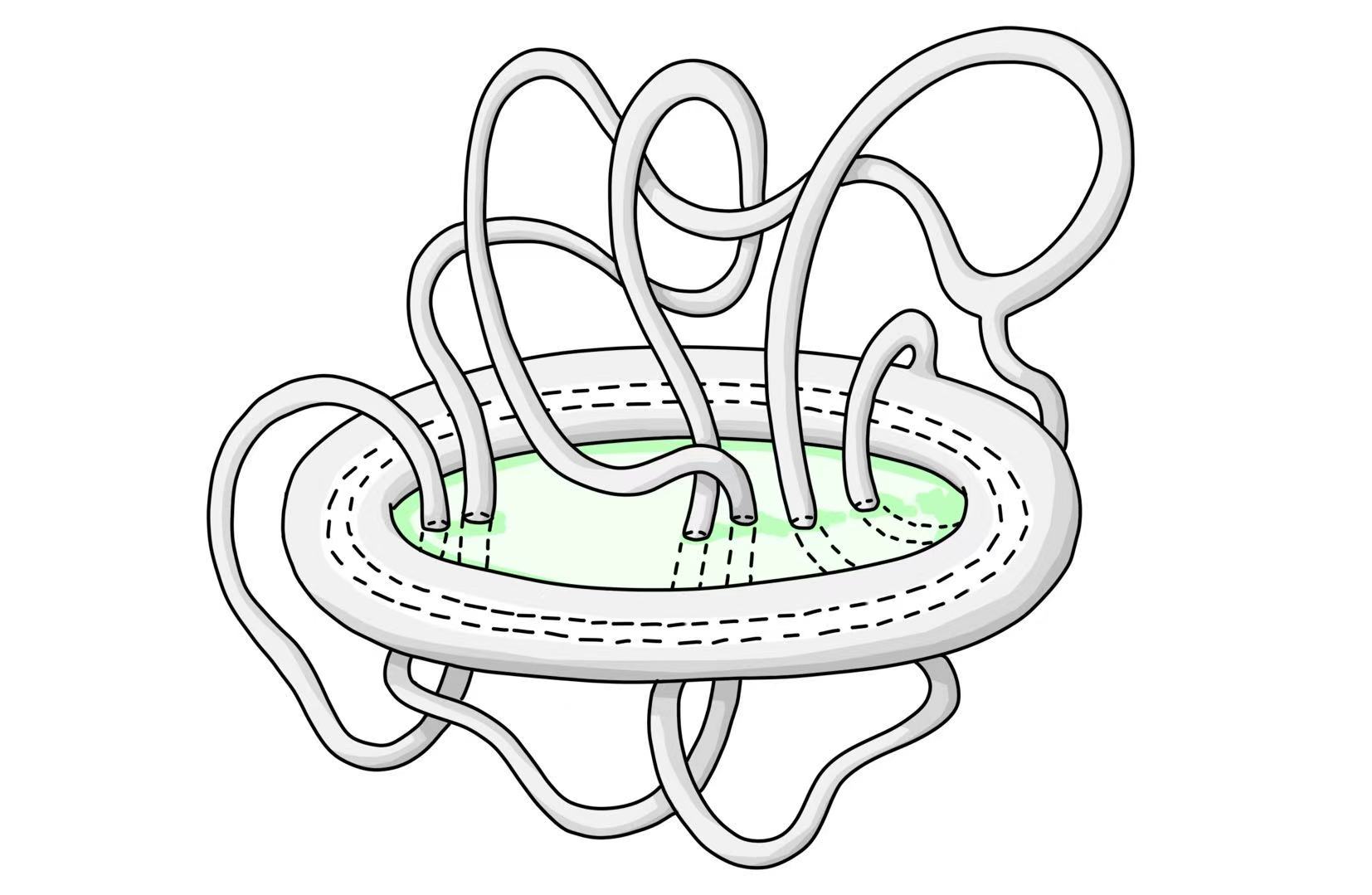}
    \caption{A disk structure of an $O$-compression body}
    \label{fig:6_1_disk_structure}
\end{figure}

\begin{definition}
Let $\mathcal H$ be an $O$-compression body, and let $D$ be a disk satisfying the following conditions:
\begin{enumerate}
    \item $\partial D \subset \partial_+ \mathcal{H}$, and there exists $A \subset \mathcal{H}$ such that $D \cup A$ is a meridian disk of $S^3 \setminus \operatorname{Int} T$;
    \item $\mathcal{H} \cap \operatorname{Int} D = D_1 \cup D_2 \cup \cdots \cup D_n$ (possibly empty), where each $D_i$ is an essential disk in $\mathcal{H}$.
\end{enumerate}
Then $\mathcal{H}$, together with such a disk $D$, is called a \textbf{disk structure} of $\mathcal{H}$, denoted by $\mathbf{D}$. Its \emph{complexity} is defined by
$c(\mathcal H,\mathbf D)=n$.
The \emph{complexity} of the $O$-compression body $\mathcal H$ is defined by $
c(\mathcal H)
=
\min\{c(\mathcal H,\mathbf D)\mid
\mathbf D\text{ is a disk structure of }\mathcal H\}$, as shown in Figure~\ref{fig:6_1_disk_structure}.
A disk structure $\mathbf D$ satisfying
$c(\mathcal H,\mathbf D)=c(\mathcal H)$ is called a \emph{minimal disk
structure} of $\mathcal H$.
\end{definition}

For any $O$-compression body $\mathcal H$, disk structures always exist.

\begin{figure}[H]
    \centering
    \includegraphics[width=1\linewidth]{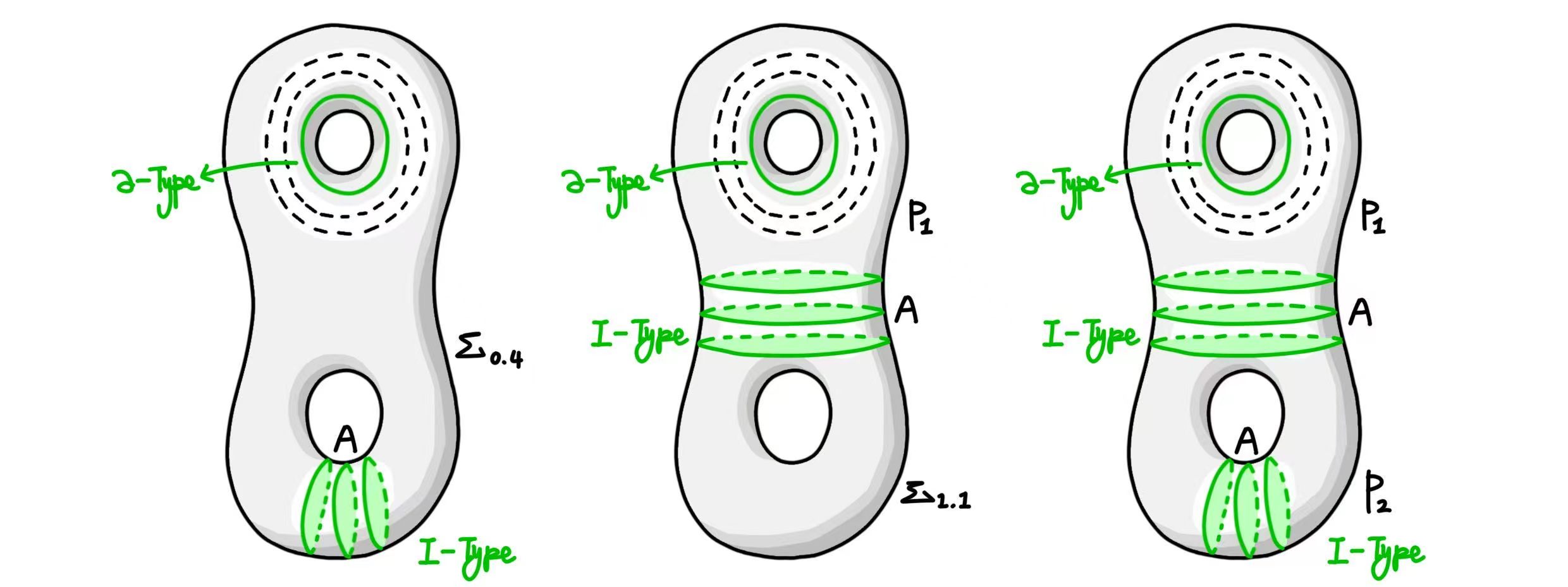}
    \caption{Three types of intersections between $\mathcal H$ and $D$ in a disk structure $\mathbf D$}
    \label{fig:6_2_three_types}
\end{figure}

For a disk structure $\mathbf D$ of $\mathcal H$, if
$\mathcal H\cap\operatorname{Int}D\neq\emptyset$, then the intersection
between $\mathcal H$ and $D$ can occur in three different ways, as shown
in Figure~\ref{fig:6_2_three_types}, and cutting $\mathcal H$ along $\mathcal H\cap\operatorname{Int}D$ gives rise to components of five possible types. A component bounded by two parallel disks is called an $A$-Part. The other four types are denoted by
$\Sigma_{0,4}$-Part, $\Sigma_{1,1}$-Part, $P_1$-Part, and $P_2$-Part, respectively,
as shown in Figure~\ref{fig:6_2_three_types}. The names of these components are determined by the topological types of the surfaces obtained from the boundaries of the corresponding components by removing open regular neighborhoods of their intersections with $D$. Such surfaces are called the \emph{characteristic surfaces} of the components. A boundary component of a characteristic surface is said to be of $\partial\text{-Type}$ if it is essential in $\mathcal H$, and of $I\text{-Type}$ otherwise.

We now prove the following proposition.

\begin{proposition}
   \label{prop:complexity eq 0}
 Let $\mathcal H$ be an $O$-compression body. Then the essential exterior
$E_e(\mathcal H)$ is boundary-reducible if and only if
$c(\mathcal H)=0$.
\end{proposition}

\begin{proof}
    If $c(\mathcal H)=0$, then there exists a disk structure
$\mathbf D$ with $c(\mathcal H,\mathbf D)=0$. By the definition of disk
structure, the essential exterior $E_e(\mathcal H)$ is boundary-reducible.
Conversely, suppose that $E_e(\mathcal H)$ is boundary-reducible and
$c(\mathcal H)=n>0$. Let $\mathbf D$ be a minimal disk structure of $\mathcal H$, and denote
its disk by $D$. Since $E_e(\mathcal H)$ is boundary-reducible, there
exists a compressing disk $D'$ for $E_e(\mathcal H)$. 
After an isotopy, we may assume that $D$ and $D'$ intersect transversely and that $|\partial D\cap\partial D'|$ is minimal. If $D\cap D'$ contains a circle component $c$ that is innermost on $D$, then $c$ bounds a subdisk $E\subset D$ with $\operatorname{Int}(E)\cap D'=\emptyset$. Replacing the subdisk of $D'$ bounded by $c$ with a slightly pushed-off copy of $E$ reduces the number of circle components of $D\cap D'$ without changing $\partial D'$. Repeating this procedure, we may assume that $D\cap D'$ contains no circle components. We consider the following cases and show that each of them leads to a
contradiction.

\textbf{Case 1:} $|\partial D \cap \partial D'|=0$.

We consider the following cases according to the type of part containing $\partial D'$.
Note that $\partial D'$ does not bound a disk on the characteristic
surface of any component.

\textbf{Case 1.1:} $\partial D'\subset A\text{-Part}$.

As shown in Figure~\ref{fig:6_3_case_1_1}, there exists a sphere $S^2$
disjoint from $D$ that separates $S^3$ into two regions, while $D$
meets both sides of $S^2$. This contradicts the connectedness of $D$.

\begin{figure}[H]
    \centering
    \includegraphics[width=1\linewidth]{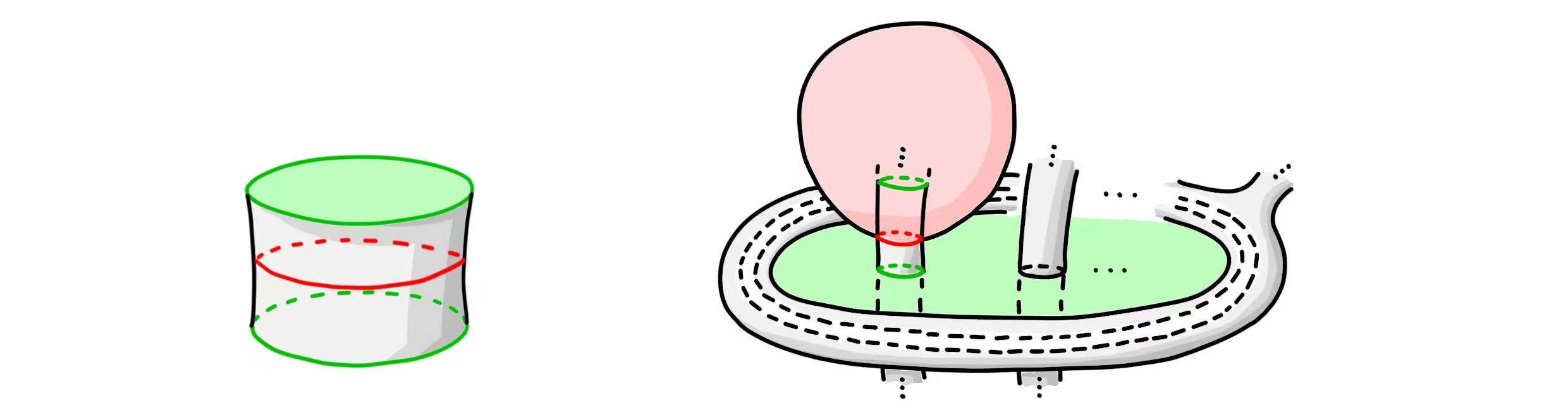}
    \caption{Case 1.1}
    \label{fig:6_3_case_1_1}
\end{figure}

\textbf{Case 1.2:} $\partial D'\subset \Sigma_{0,4}\text{-Part}$.

The curve $\partial D'$ separates the characteristic surface of the
$\Sigma_{0,4}\text{-Part}$ into two sides. We consider the types of the boundary
curves of the characteristic surface on these two sides.

\textbf{Case 1.2.1:}  One side has only one boundary component, and this
boundary component is of $\partial\text{-Type}$.

Then we obtain a disk structure of $\mathcal H$ with complexity zero,
contradicting $c(\mathcal H)=n>0$.

\textbf{Case 1.2.2:} One side has only one boundary component, and this
boundary component is of $I\text{-Type}$.

Then the same argument as in Case 1.1 gives a contradiction.

\textbf{Case 1.2.3:}  Each side of $\partial D'$ has two boundary components, and the two boundary components on the same side are of the same type.

As shown in Figure~\ref{fig:6_4_case_1_2_3}, $\partial D'$ bounds a disk $E$ such that $E\cap D'=\partial D'$. The union $E\cup D'$ forms an embedded sphere $S^2$ disjoint from $D$. Since $D$ meets both sides of $S^2$, we obtain a contradiction to the connectedness of $D$, as in Case 1.1.

\begin{figure}[H]
    \centering
    \includegraphics[width=1\linewidth]{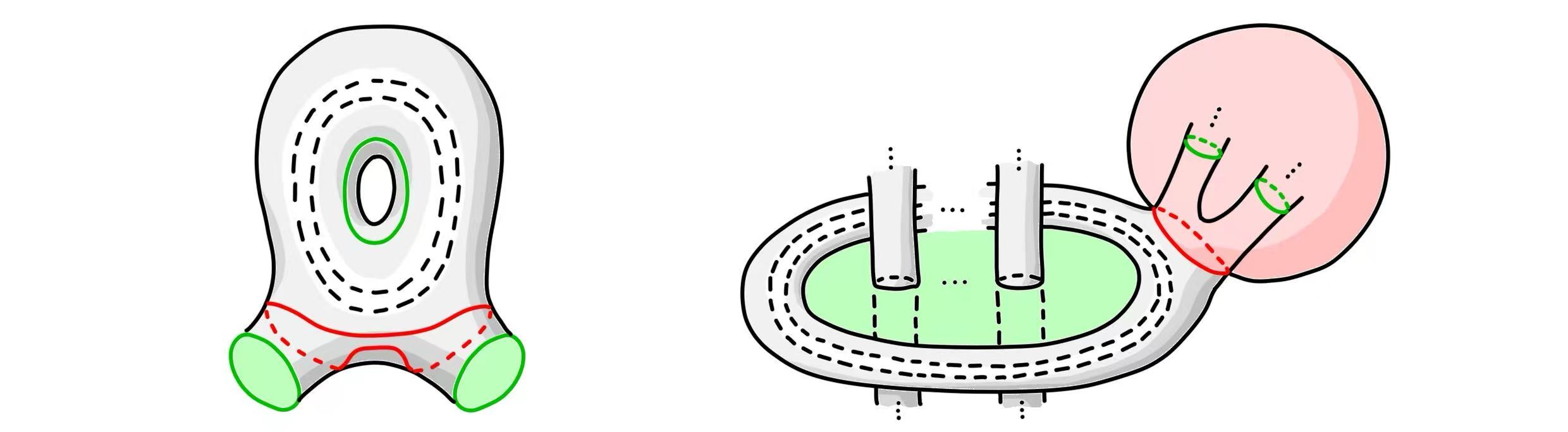}
    \caption{Case 1.2.3}
    \label{fig:6_4_case_1_2_3}
\end{figure}

\textbf{Case 1.2.4:}  Each side of $\partial D'$ has two boundary components, and
the two boundary components on the same side are of different types.

As shown in Figure~\ref{fig:6_5_case_1_2_4}, we obtain a disk structure of complexity zero,
which contradicts $c(\mathcal H)=n>0$.

\begin{figure}[H]
    \centering
    \includegraphics[width=1\linewidth]{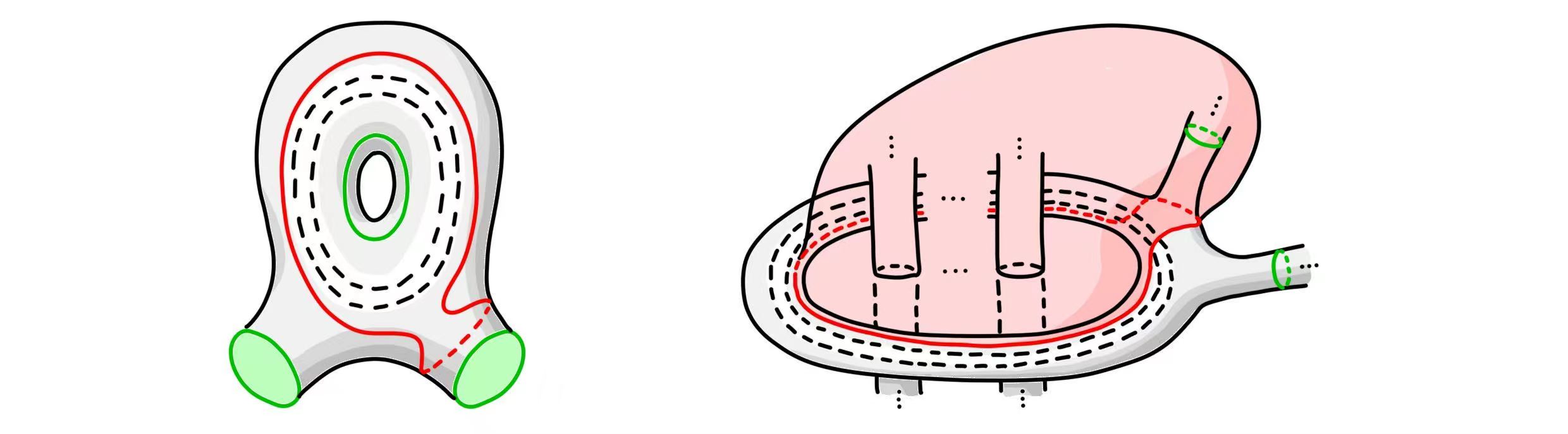}
    \caption{Case 1.2.4}
    \label{fig:6_5_case_1_2_4}
\end{figure}

\textbf{Case 1.3:} $\partial D'\subset \Sigma_{1,1}\text{-Part}$.

If $\partial D'$ is
isotopic to an $I\text{-Type}$ boundary on the characteristic surface, then we can isotope this part across
$D$, reducing the complexity of the disk structure. Otherwise, $D'$ is a compressing disk for the exterior of the
$\Sigma_{1,1}\text{-Part}$, and hence the $\Sigma_{1,1}\text{-Part}$ must be a tubular
neighborhood of the trivial knot. Since $D'$ is a compressing disk for $E_e(\mathcal H)$, it is disjoint from all other parts. Thus, the union of the $\Sigma_{1,1}$-Part and a sufficiently small regular neighborhood of $D'$ forms a 3-ball that meets $D$ only in the attaching disk of this part and is disjoint from the remaining parts. As shown in Figure~\ref{fig:6_6_case_1_3}, we can again isotope this part across $D$ to
reduce the complexity, contradicting the minimality of the disk
structure.

\begin{figure}[H]
    \centering
    \includegraphics[width=1\linewidth]{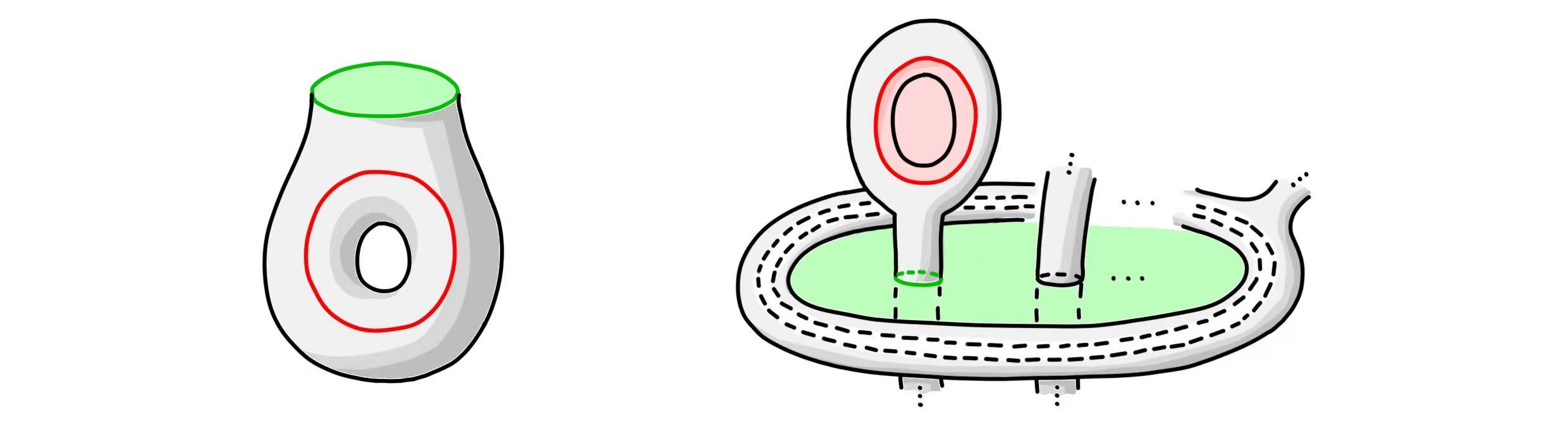}
    \caption{Case 1.3}
    \label{fig:6_6_case_1_3}
\end{figure}

\textbf{Case 1.4:} $\partial D'\subset P_1 \text{-Part}$ or $\partial D'\subset  P_2\text{-Part}$.

The same argument as in Cases 1.1 and 1.2.1 gives a contradiction.

\textbf{Case 2:} $|\partial D \cap \partial D'|\ge 1$.

Let $F_D=D\setminus\operatorname{Int}(\mathcal H)$. Then
$F_D\cap D'$ consists of a finite collection of arcs, as shown in Figure~\ref{fig:6_7_arc_condition}. By the
minimality of the intersection, $F_D$ contains no bigons between these
arcs; otherwise, the number of intersections can be reduced. Choose an outermost disk $D_0$ of $D'$ such that
$\partial D_0=\alpha\cup\beta$, 
where $\alpha\subset\partial D'$ and $\beta\subset F_D\cap D'$.

We consider separately the cases according to the component containing $\alpha$. Note that $\alpha$ bounds no bigons on the characteristic surface of any component.

\begin{figure}[H]
    \centering
    \includegraphics[width=1\linewidth]{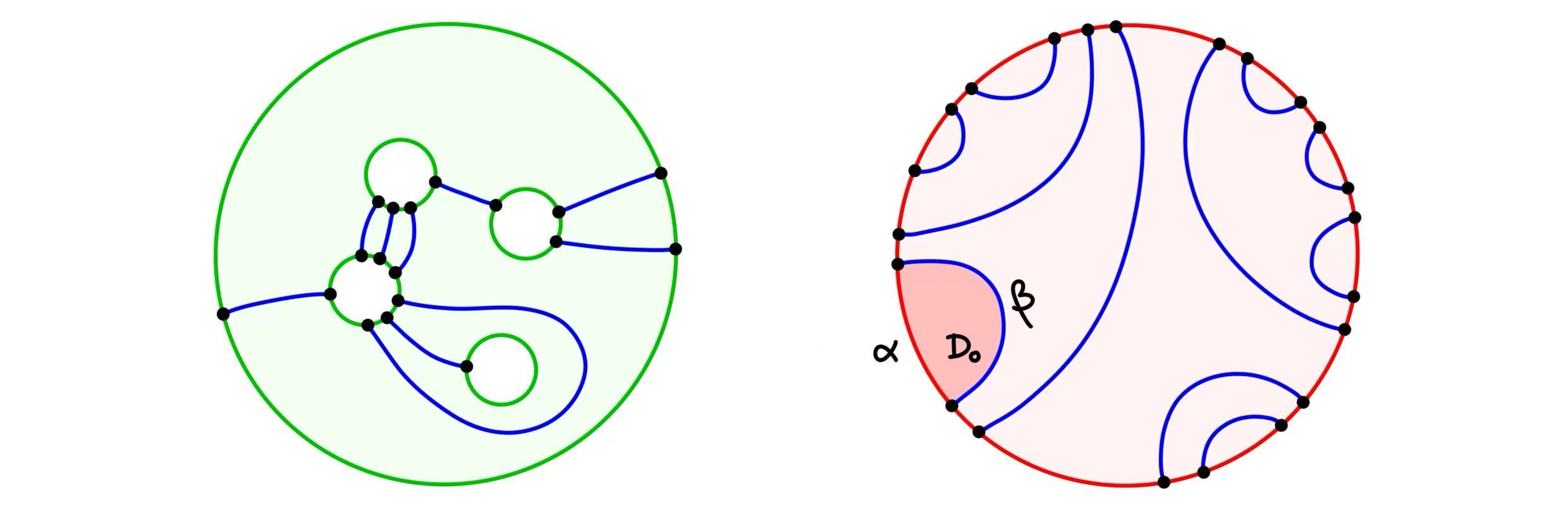}
    \caption{The intersection of $F_D$ with $D'$}
    \label{fig:6_7_arc_condition}
\end{figure}

\textbf{Case 2.1:} $\alpha\subset A\text{-Part}$.

As shown in Figure~\ref{fig:6_8_case_2_1}, by an isotopy, we obtain a disk structure with smaller complexity, which
contradicts the minimality of the disk structure.
 
\begin{figure}[H]
    \centering
    \includegraphics[width=1\linewidth]{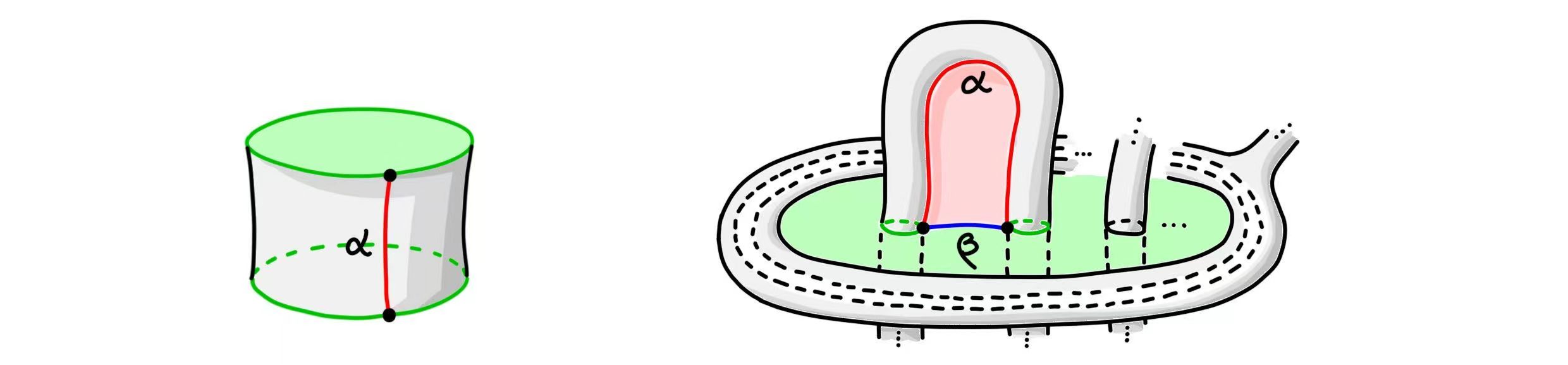}
    \caption{Case 2.1}
    \label{fig:6_8_case_2_1}
\end{figure}

\textbf{Case 2.2:} $\alpha\subset \Sigma_{0,4}\text{-Part}$.

We consider the types of boundary components on the characteristic surface of this component that contain the endpoints of $\alpha$.

\textbf{Case 2.2.1:}  The two endpoints of $\alpha$ lie on different boundary
components, and both boundary components
are of $I\text{-Type}$.

Suppose first that the two boundary components arise from the same disk component of $D\cap\mathcal H$. In this case, $\operatorname{Int}D\cap\mathcal H$ has exactly one disk component, as can be seen from Figure~\ref{fig:6_2_three_types}. Thus, $\alpha\cup\beta$ can be isotoped in $E(U)=S^3\setminus\operatorname{Int}T$ to intersect $D$ transversely in exactly one point. Hence $\alpha\cup\beta$ is not null-homotopic in $E(U)$, contradicting the fact that it bounds the disk $D_0$.

Otherwise, as shown in Figure~\ref{fig:6_9_case_2_2_1}, an isotopy yields a disk structure with smaller complexity, which contradicts the minimality of the disk structure.

\begin{figure}[H]
    \centering
    \includegraphics[width=1\linewidth]{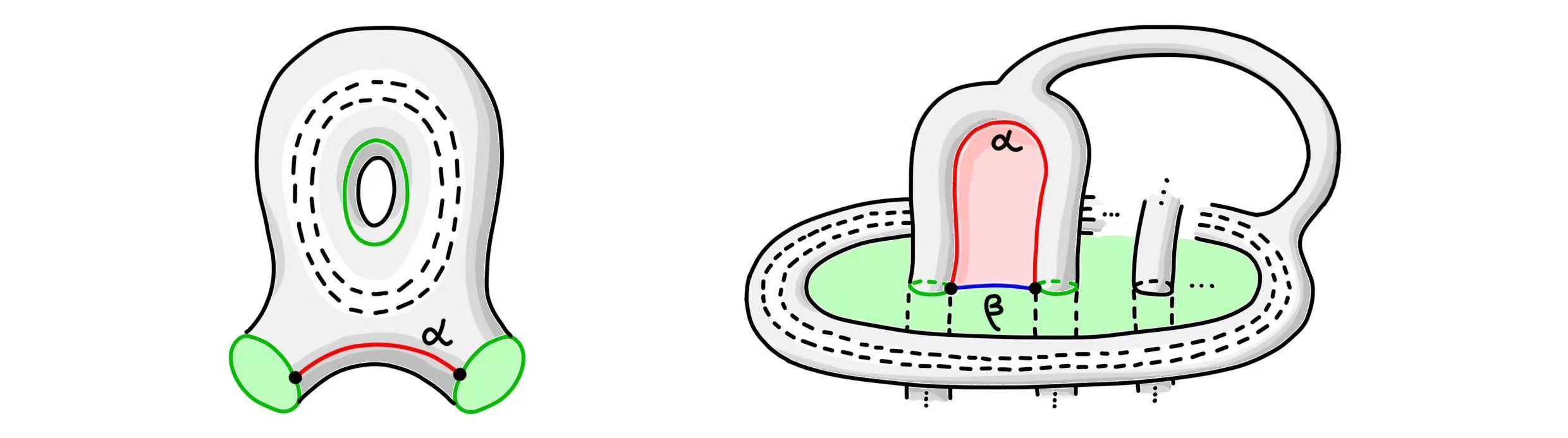}
    \caption{Case 2.2.1}
    \label{fig:6_9_case_2_2_1}
\end{figure}

\textbf{Case 2.2.2:} The two endpoints of $\alpha$ lie on the same $I\text{-Type}$ boundary
component, and $\alpha$ does not separate the $\partial\text{-Type}$ boundary
components.

Since $\partial D'$ bounds no bigons on the characteristic surface of the $A\text{-Part}$, the numbers of its intersection points with the two $I\text{-Type}$ boundary components of the $\Sigma_{0,4}$-Part are equal. However, as shown on the left side of Figure~\ref{fig:6_10_case_2_2_2}, these two numbers are not equal, which is a contradiction.

\begin{figure}[H]
    \centering
    \includegraphics[width=1\linewidth]{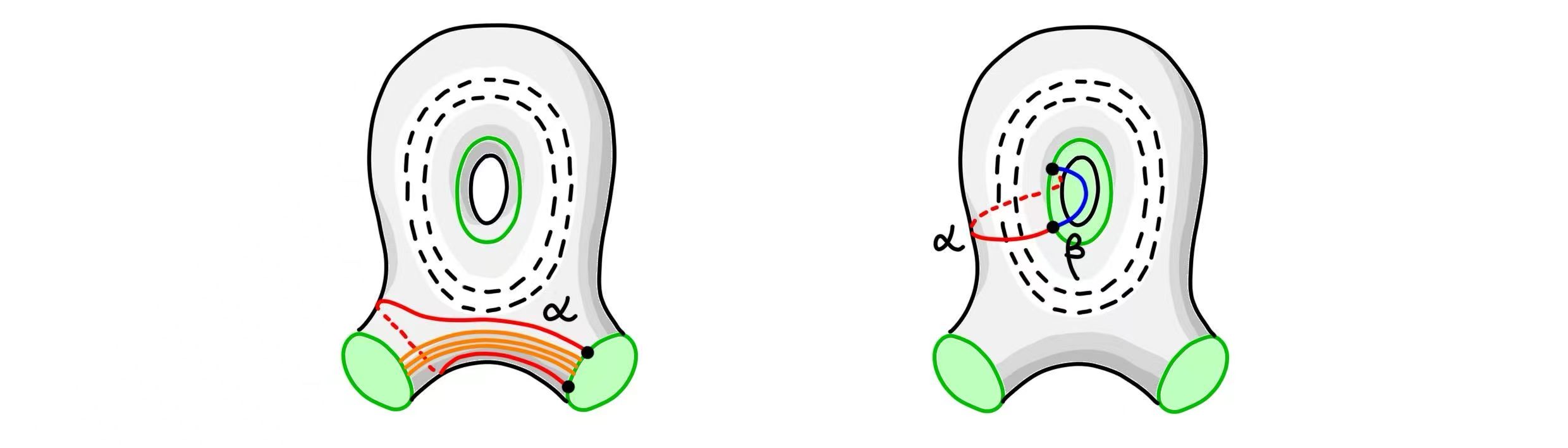}
    \caption{Case 2.2.2 and Case 2.2.4}
    \label{fig:6_10_case_2_2_2}
\end{figure}

\textbf{Case 2.2.3:} The two endpoints of $\alpha$ lie on the same $I\text{-Type}$ boundary
component, and $\alpha$ separates the $\partial\text{-Type}$ boundary
components.

As shown in Figure~\ref{fig:6_11_case_2_2_3}, $\beta$ together with an arc on the boundary of $F_D$ bounds a disk $\hat{D}$ in $D$. Let $D'' = D_0 \cup \hat{D}$. Then we obtain a new disk structure $\mathbf{D}''$ of smaller complexity, which contradicts the minimality.

\begin{figure}[H]
    \centering
    \includegraphics[width=1\linewidth]{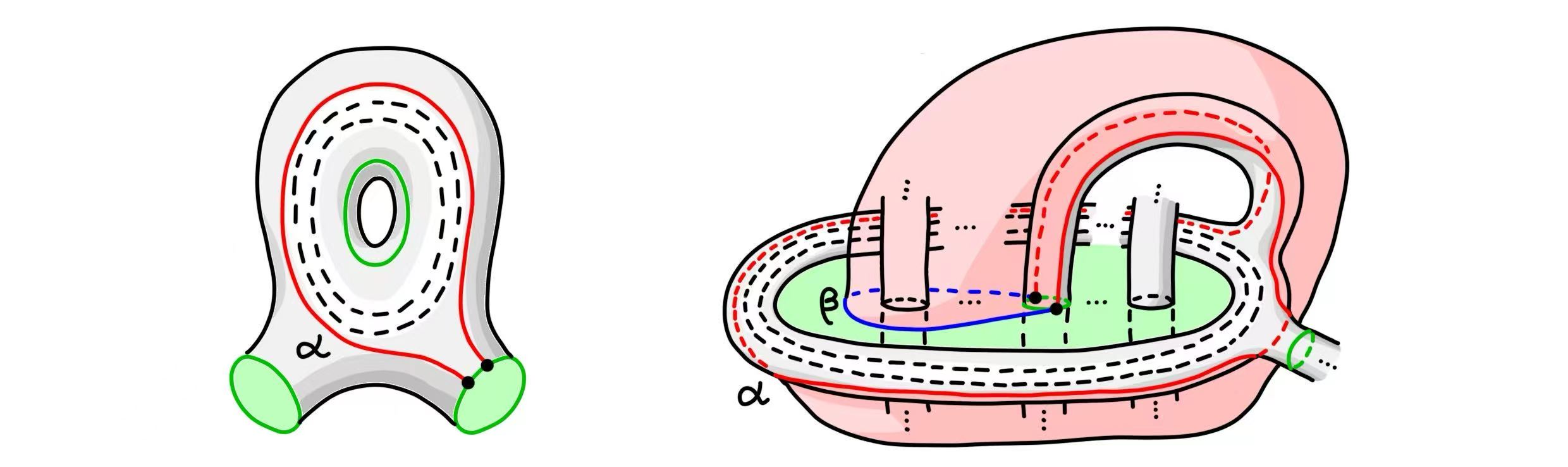}
    \caption{Case 2.2.3}
    \label{fig:6_11_case_2_2_3}
\end{figure}

\textbf{Case 2.2.4:} The two endpoints of $\alpha$ lie on distinct boundary components, both of which are of $\partial\text{-Type}$.

As shown on the right side of Figure~\ref{fig:6_10_case_2_2_2}, $\alpha\cup\beta$ is not null-homotopic in $E(U)$, which is a contradiction.

\textbf{Case 2.2.5:} The two endpoints of $\alpha$ lie on the same $\partial\text{-Type}$ boundary component.

As shown in Figure~\ref{fig:6_12_case_2_2_5}, by an isotopy, we obtain a disk structure with smaller complexity, which
contradicts the minimality of the disk structure.

\begin{figure}[H]
    \centering
    \includegraphics[width=1\linewidth]{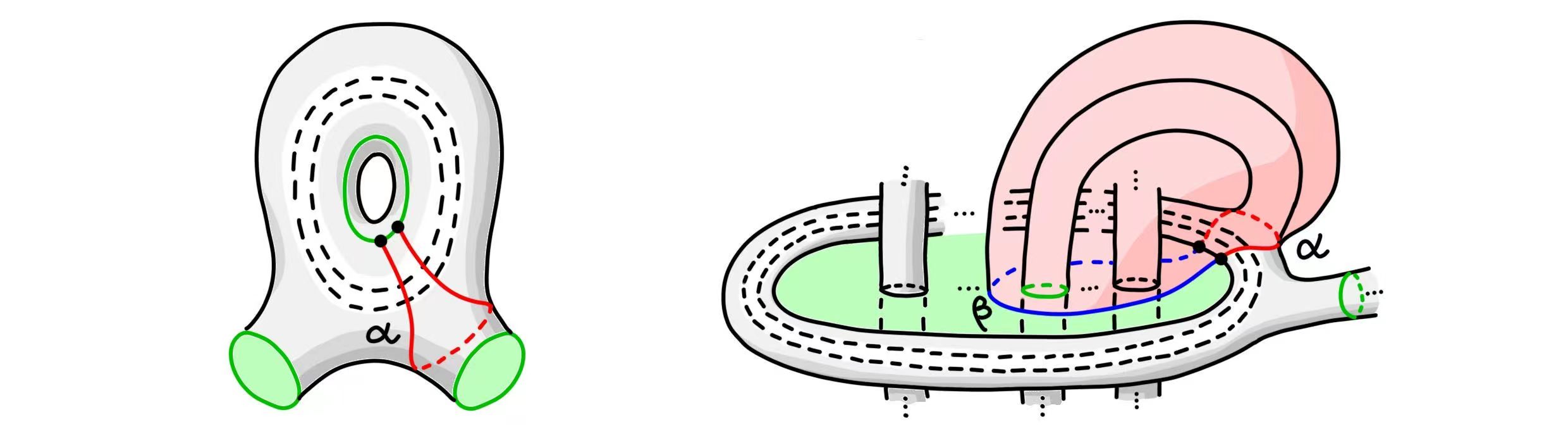}
    \caption{Case 2.2.5}
    \label{fig:6_12_case_2_2_5}
\end{figure}

\textbf{Case 2.2.6:} The two endpoints of $\alpha$ lie on distinct boundary components, one of which is of $\partial\text{-Type}$ and the other of $I\text{-Type}$.

As shown in Figure~\ref{fig:6_13_case_2_2_6}, by an isotopy, we obtain a disk structure with smaller complexity, which
contradicts the minimality of the disk structure.

\begin{figure}[H]
    \centering
    \includegraphics[width=1\linewidth]{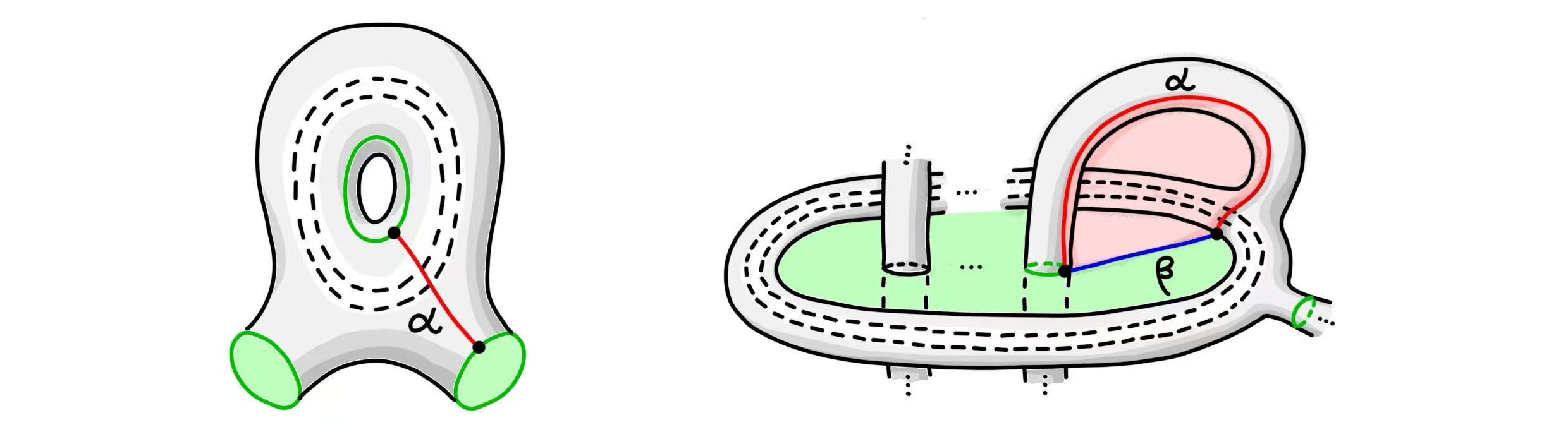}
    \caption{Case 2.2.6}
    \label{fig:6_13_case_2_2_6}
\end{figure}

\textbf{Case 2.3:} $\alpha\subset \Sigma_{1,1}\text{-Part}$.

As shown on the right side of Figure~\ref{fig:6_14_case_2_3}, $\beta$ together with an arc on the boundary of $F_D$ bounds a disk $\hat{D}$ in $D$. Let $D'' = D_0 \cup \hat{D}$. Then $D''$ is a compressing disk for the exterior of this $\Sigma_{1,1}$-Part, and hence this $\Sigma_{1,1}$-Part can only be a tubular neighborhood of the trivial knot. The union of this part and a sufficiently small regular neighborhood of $D''$ forms a 3-ball. By isotoping $D$ across this 3-ball, we reduce the complexity of the disk structure, contradicting its minimality.

\begin{figure}[H]
    \centering
    \includegraphics[width=1\linewidth]{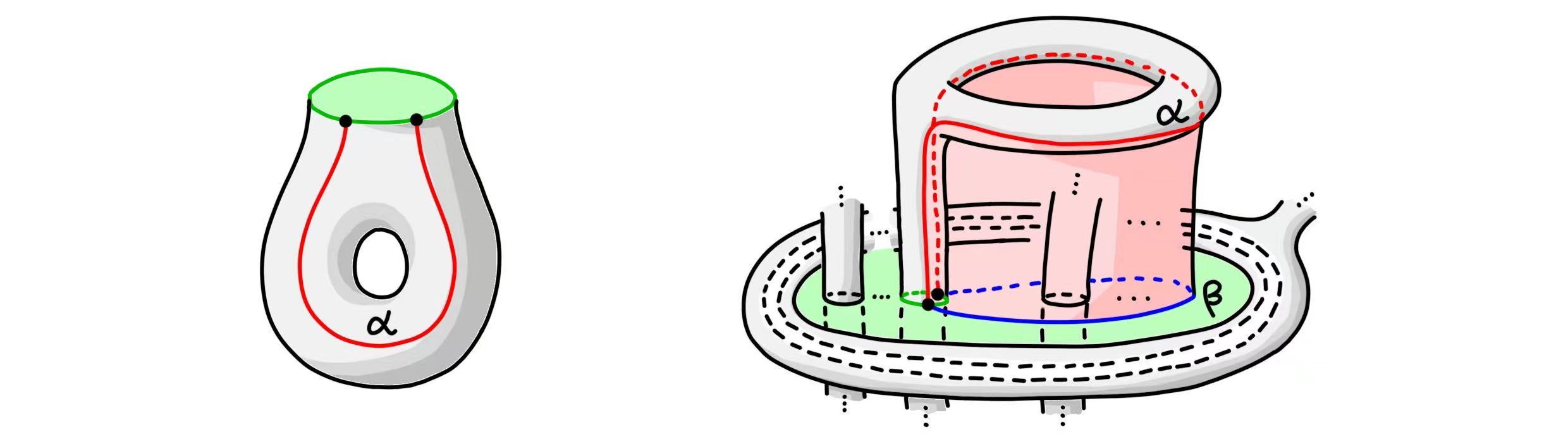}
    \caption{Case 2.3}
    \label{fig:6_14_case_2_3}
\end{figure}

\textbf{Case 2.4:} $\alpha\subset P_1\text{-Part}$.

If both endpoints of $\alpha$ lie on the $I\text{-Type}$ boundary component, then $\alpha$ separates the two $\partial\text{-Type}$ boundary components, as in Case~2.2.3. If both endpoints lie on $\partial\text{-Type}$ boundary components, apply Case~2.2.4 for distinct components and Case~2.2.5 for the same component. For endpoints of different types, apply Case~2.2.6.

\textbf{Case 2.5:} $\alpha\subset P_2\text{-Part}$.

Let \(C_0\), \(C_1\), and \(C_2\) be the boundary components of the characteristic surface, where \(C_0\) corresponds to a separating disk and \(C_1\) and \(C_2\) correspond to nonseparating disks.

If both endpoints lie on $C_1$ or both on $C_2$, argue as in Case~2.2.2.

If both lie on $C_0$, isotoping this part across $D$ reduces the complexity, contradicting minimality (Figure~\ref{fig:6_15_case_2_5}).

For endpoints on distinct components, argue as in Case~2.2.1.\qedhere

\begin{figure}[H]
    \centering
    \includegraphics[width=1\linewidth]{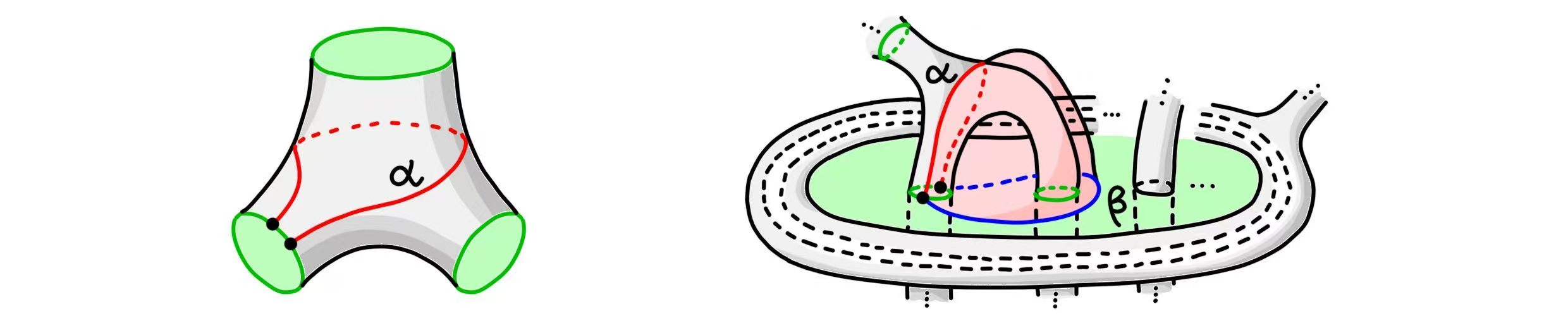}
    \caption{Case 2.5}
    \label{fig:6_15_case_2_5}
\end{figure}

\end{proof}

\section{Classification of Genus-Two Twist Surfaces}\label{sec:twist}

We classify genus-two twist surfaces in terms of spatial graphs.

\subsection{The \texorpdfstring{$O$}{O}-Theta Presentation of \texorpdfstring{$u$}{u}-Twist Surfaces}

\begin{theorem}
\label{thm:unsplittable class}
Let $F$ be a genus-two spatial surface. Then $F$ is a $u$-twist surface if and only if $F$ has an irreducible $O$-theta presentation $O_{\theta_U;K}$, which is unique up to $\Delta$-equivalence.
\end{theorem}

\begin{proposition}
\label{prop:O theta graph}
For an $O$-theta graph $\theta$, its exterior $E(\theta)$ is boundary-reducible if and only if there exists a knot $K'$ such that $\theta \overset{\Delta}{\sim} \theta_0 \#_I K'$.
\end{proposition}

\begin{proof}
    For an $O$-theta graph $\theta$, suppose there exists a knot $K'$ such that $\theta \overset{\Delta}{\sim} \theta_0 \#_I K'$. Then $E(\theta) \cong E(\theta_0 \#_I K')$, and the latter is boundary-reducible; hence $E(\theta)$ is boundary-reducible. We now prove the converse.

Suppose $E(\theta)$ is boundary-reducible, and let $(\mathcal{H}, \gamma)$ be the marked $O$-compression body corresponding to $\theta$. Then $E_e(\mathcal{H}) \cong E(\theta)$ is boundary-reducible. By Proposition~\ref{prop:complexity eq 0}, we obtain $c(\mathcal{H}) = 0$, so there exists a minimal disk structure $\mathbf{D}$ such that $c(\mathcal{H}, \mathbf{D}) = 0$. For the disk structure $\mathbf{D}$, one can easily construct a marked $O$-compression body $(\mathcal{H}, \gamma')$ of $\mathcal{H}$ such that the $O$-theta graph it determines has the form $\theta_0 \#_I K'$, where $K'$ is some knot. Finally, by Proposition~\ref{prop:Delta eq of O theta}, we obtain $\theta \overset{\Delta}{\sim} \theta_0 \#_I K'$.
\end{proof}

\begin{proof}[Proof of Theorem~\ref{thm:unsplittable class}]
Let \(F\) be a genus-two $u$-twist surface, and let \(X_1\) and \(X_2\) be the closures of the two components of \(S^3\setminus F\). Without loss of generality, assume that $\operatorname{ch}(X_1)=\{1\}$ and $\operatorname{ch}(X_2)=\{2\}$. Let \(D\) be the unique nonseparating compressing disk in \(X_1\) up to isotopy. Compressing \(F\) along \(D\) yields a torus \(T\), which separates \(S^3\) into two components, whose closures are $\overline{X_1\setminus N(D)}=E(K)$ and $X_2\cup N(D)=N(K)$, where \(K\) is a nontrivial knot. Thus, \(F\) can be recovered from \(T\) by attaching a tube on the \(N(K)\)-side.

Reversing the \(K\)-type knotting operation, we replace \(E(K)\) by a trivially embedded solid torus \(N(U)\), identifying the meridian and preferred longitude of \(U\) with the preferred longitude and meridian of \(K\), respectively. Consequently, the characteristic compression body \(\mathcal H_1\) of \(X_1\) becomes an \(O\)-compression body. Choose an arbitrary orientation of \(K\). This determines the orientation of \(U\) via the inverse \(K\)-type knotting operation. Reversing the orientation of \(K\) simultaneously reverses that of \(U\), which yields the same \(O\)-presentation by our convention.

By choosing a mark on this \(O\)-compression body, we obtain a corresponding \(O\)-theta graph \(\theta_U\), and hence an \(O\)-presentation \(O_{\theta_U;K}\) of \(F\). Since \(K\) is nontrivial and \(E(\theta_U)\cong X_2\) is boundary-irreducible, it follows from Proposition~\ref{prop:O theta graph} that this \(O\)-presentation is irreducible. Since \(\mathcal H_1\) is unique up to isotopy and the gluing is determined by the meridian and preferred longitude of \(K\), the resulting \(O\)-compression body is unique up to isotopy, subject to our orientation convention. Although the choice of the mark is not unique, any two such marks are \(m\)-equivalent by Proposition~\ref{prop:m change}. Hence, by Proposition~\ref{prop:Delta eq of O theta}, the corresponding \(O\)-theta graphs are \(\Delta\)-equivalent. Therefore, the \(O\)-presentation of \(F\) is unique up to \(\Delta\)-equivalence.

Conversely, suppose that \(F\) has an irreducible \(O\)-presentation \(O_{\theta;K}\). By construction, one side of \(F\) is obtained from the exterior of a nontrivial knot \(K\) by attaching a single \(1\)-handle, while the other is homeomorphic to \(E(\theta)\), which is boundary-irreducible by Proposition~\ref{prop:O theta graph}. Hence \(\operatorname{Ch}(F)=\{\{1\},\{2\}\}\), and thus \(F\) is a $u$-twist surface.

\end{proof}

\subsection{The \texorpdfstring{$O$}{O}-Handcuff Presentation of \texorpdfstring{$s$}{s}-Twist Surfaces}

\begin{theorem}
\label{thm:splittable class}
Let $F$ be a genus-two spatial surface. Then $F$ is an $s$-twist surface if and only if $F$ has an irreducible $O$-handcuff presentation $O_{\phi_{U_1,U_2};K_1,K_2}$, which is unique up to symmetry.
\end{theorem}

A spatial graph $G$ is said to be \emph{minimally knotted} if it is non-planar and, for every edge $e$ of $G$, the subgraph $G \setminus \operatorname{Int}(e)$ is planar.

The following theorem is due to Ozawa and Tsutsumi~\cite[Theorem~1.2]{MRMinKnotted}.

\begin{theorem}
    \label{thm:min knotted}
Let $G$ be a minimally knotted spatial graph whose underlying graph is planar.
Then $E(G)$ is boundary-incompressible.
\end{theorem}

Theorem~\ref{thm:min knotted} immediately implies the following proposition.

\begin{proposition}
\label{prop:O handcuff graph}
For an $O$-handcuff graph $\phi$, its exterior $E(\phi)$ is boundary-reducible if and only if $\phi$ is trivial.
\end{proposition}

\begin{proof}[Proof of Theorem~\ref{thm:splittable class}]

Let \(F\) be a genus-two $s$-twist surface, and let \(X_1\) and \(X_2\) be the closures of the two components of \(S^3\setminus F\). Without loss of generality, assume that $\operatorname{ch}(X_1)=\{1,1\}$ and $\operatorname{ch}(X_2)=\{2\}$. Let \(D\) be the unique separating compressing disk in \(X_1\) up to isotopy. Compressing \(F\) along \(D\) yields two tori \(T_1\) and \(T_2\). Then $\overline{X_1\setminus N(D)}=E(K_1)\sqcup E(K_2)$, and \(X_2\cup N(D)\) is homeomorphic to the exterior of the trivial two-component link, where \(K_1\) and \(K_2\) are nontrivial knots. Thus, \(F\) can be recovered by attaching a tube connecting \(T_1\) and \(T_2\).

As in the proof of Theorem~\ref{thm:unsplittable class}, reversing the \(K_i\)-type knotting operations, we replace each \(E(K_i)\) by a trivially embedded solid torus \(N(U_i)\) for \(i=1,2\), where \(U_1\cup U_2\) is the trivial two-component link. Orient \(K_1\) and \(K_2\) arbitrarily, which determines the orientations of \(U_1\) and \(U_2\), respectively. Joining \(U_1\) and \(U_2\) by the core arc of the tube, extended radially at both ends, yields an \(O\)-handcuff graph \(\phi_{U_1,U_2}\), and hence an \(O\)-presentation \(O_{\phi_{U_1,U_2};K_1,K_2}\) of \(F\). Since \(E(\phi_{U_1,U_2})\cong X_2\) is boundary-irreducible, this presentation is irreducible by Proposition~\ref{prop:O handcuff graph}.

Since \(D\) is unique up to isotopy and the gluings are determined by the meridians and preferred longitudes of \(K_1\) and \(K_2\), the only remaining ambiguity, subject to our orientation convention, is the ordering of the two components. Therefore, the \(O\)-presentation is unique up to symmetry.

Conversely, suppose that \(F\) admits an irreducible \(O\)-handcuff presentation \(O_{\phi_{U_1,U_2};K_1,K_2}\). By construction, one side of \(F\) is the boundary connected sum of the exteriors of two nontrivial knots \(K_1\) and \(K_2\), while the other is homeomorphic to \(E(\phi_{U_1,U_2})\), which is boundary-irreducible by Proposition~\ref{prop:O handcuff graph}. Hence $\operatorname{Ch}(F)=\{\{1,1\},\{2\}\}$, and thus \(F\) is an $s$-twist surface.
\end{proof}

\section{Proof of the Main Theorem}\label{sec:main-proof}

\begin{proof}[Proof of Lemma~\ref{lem:equivalent-O-graphs}]
We give the proof for $O$-theta presentations.
The case of $O$-handcuff presentations is analogous.
Let $G=\theta_U$ and $G'=\theta'_{U'}$, and let $K$ and $K'$
be the corresponding oriented knots. Denote by $F$ and $F'$
the resulting surfaces, respectively.

Since $\theta_U$ and $\theta'_{U'}$ are equivalent, there
exists an ambient isotopy of $S^3$ carrying $\theta_U$ to
$\theta'_{U'}$ and preserving the orientation of the $O$-part.
Choosing the regular neighborhoods accordingly, we obtain
an orientation-preserving homeomorphism $f:E(U)\longrightarrow E(U')$
such that $f(\partial N(\theta))=\partial N(\theta')$.

The $K$-type and $K'$-type knotting operations induce
orientation-preserving homeomorphisms
\[
j:E(U)\longrightarrow N(K),\qquad
j':E(U')\longrightarrow N(K'),
\]
respectively. By construction,
\[
F=j(\partial N(\theta)),\qquad
F'=j'(\partial N(\theta')).
\]
Hence the homeomorphism $\widetilde f=j'\circ f\circ j^{-1}
:N(K)\longrightarrow N(K')$ satisfies $\widetilde f(F)=F'$.

Since $K$ and $K'$ are equivalent as oriented knots,
there exists an orientation-preserving homeomorphism $g:E(K)\longrightarrow E(K')$
preserving the meridians and preferred longitudes.

Recall that $j$ sends the meridian and preferred longitude
of $U$ to the preferred longitude and meridian of $K$,
respectively, and likewise for $j'$. Since $f$ preserves
the meridians and preferred longitudes of $U$ and $U'$,
so does $\widetilde f$ for $K$ and $K'$.
Thus, the restrictions of $\widetilde f$ and $g$ to
$\partial N(K)$ induce the same map on first homology
and are therefore isotopic.

After adjusting $g$ in a collar of $\partial E(K)$,
we may assume that $\widetilde f|_{\partial N(K)}
=g|_{\partial E(K)}$. Consequently, $\widetilde f$ and $g$ glue together to give
an orientation-preserving homeomorphism
\[
\widetilde f\cup g:
N(K)\cup E(K)\longrightarrow N(K')\cup E(K')
\]
carrying $F$ onto $F'$. Hence $F$ and $F'$ are ambiently isotopic.\qedhere

\end{proof}

We now derive the seven classes in Table~\ref{tab:genus2} and classify the surfaces in each class up to ambient isotopy.

\begin{proof}[Proof of the Main Theorem]

Let $F$ be a genus-two spatial surface, with $\operatorname{Ch}(F) = \{\operatorname{ch}(X_1), \operatorname{ch}(X_2)\}$. Up to interchanging $X_1$ and $X_2$, it suffices to
consider the following four possibilities.

(1) $\operatorname{ch}(X_1)=\{1\}$.

$X_1$ has exactly one nonseparating compressing disk up to isotopy, and cutting along it yields a knot exterior $E(K)$. Hence $F$ has an $O$-theta presentation $O_{\theta;K}$, where $K$ is nontrivial.

If $O_{\theta;K}$ is irreducible, then by Theorem~\ref{thm:unsplittable class}, $F$ is a $u$-twist surface and this presentation is unique up to $\Delta$-equivalence. Thus $\operatorname{ch}(X_2) = \{2\}$.

If $O_{\theta;K}$ is reducible, then there exists $K'$ such that $\theta \overset{\Delta}{\sim} \theta_0 \#_I K'$. If $K'$ is nontrivial, then $\operatorname{ch}(X_2) = \{1\}$; if $K'$ is trivial, then $\operatorname{ch}(X_2) = \emptyset$.

(2) $\operatorname{ch}(X_1)=\{1,1\}$.

$X_1$ has exactly one separating compressing disk up to isotopy, and cutting along it yields two disjoint knot exteriors $E(K_1)$ and $E(K_2)$. Hence $F$ has an $O$-handcuff presentation $O_{\phi;K_1,K_2}$, where $K_1$ and $K_2$ are nontrivial.

If $O_{\phi;K_1,K_2}$ is irreducible, then by Theorem~\ref{thm:splittable class}, $F$ is an $s$-twist surface and this presentation is unique up to symmetry. Thus $\operatorname{ch}(X_2) = \{2\}$.

If $O_{\phi;K_1,K_2}$ is reducible, then $\operatorname{ch}(X_2) = \emptyset$.

(3) $\operatorname{ch}(X_1)=\{2\}$ and $\operatorname{ch}(X_2)\notin\{\{1\},\{1,1\}\}$.

Since $F$ is compressible in $S^3$, it follows that $\operatorname{ch}(X_2) = \emptyset$. In this case, $F$ is the boundary of a handlebody-knot whose exterior is boundary-irreducible.

(4) $\operatorname{ch}(X_1)=\operatorname{ch}(X_2)=\emptyset$.

In this case, $F$ is a genus-two Heegaard surface.

This exhausts all possibilities for $\operatorname{Ch}(F)$
and yields the seven classes in Table~\ref{tab:genus2}.
It remains to establish the isotopy classification.

Let $F'$ be another genus-two spatial surface in $S^3$.
If $F'$ is ambiently isotopic to $F$, then
$\operatorname{Ch}(F')=\operatorname{Ch}(F)$.
We now consider the seven possibilities for
$\operatorname{Ch}(F)$ listed in Table~\ref{tab:genus2}.

\medskip
\noindent
\textbf{Case 1:} $\operatorname{Ch}(F)=\{\emptyset,\emptyset\}$.

Both $F$ and $F'$ are genus-two Heegaard surfaces of $S^3$. By Waldhausen's theorem~\cite{Waldhausen1968HeegaardZerlegungenD3}, they are ambiently isotopic.

\medskip
\noindent
\textbf{Case 2:} $\operatorname{Ch}(F)=\{\emptyset,\{2\}\}$.

Let $F=\partial B$ and $F'=\partial B'$, where $B$ and $B'$ are genus-two handlebodies with boundary-irreducible exteriors. Since the handlebody is the unique boundary-reducible side in each case, $F$ and $F'$ are ambiently isotopic if and only if $B$ and $B'$ are ambiently isotopic.

\medskip
\noindent
\textbf{Case 3:} $\operatorname{Ch}(F)=\{\emptyset,\{1\}\}$.

Suppose that $F$ and $F'$ have $O$-presentations $O_{\theta_0;K}$ and $O_{\theta_0;L}$, respectively. If $F$ and $F'$ are ambiently isotopic, then by the uniqueness of the characteristic compression body up to isotopy, the ambient isotopy can be adjusted to carry $E(K)$ to $E(L)$. Hence it carries their complementary solid tori to each other, and thus $K$ and $L$ are equivalent as unoriented knots.

Conversely, realize $\theta_0$ as a circle $U$ together with a diameter $I$. A rotation through $\pi$ about $I$ preserves $\theta_0$ and reverses the orientation of $U$. By our orientation convention, $O_{\theta_0;K}$ and $O_{\theta_0;\overline{K}}$ represent ambiently isotopic surfaces. Hence the unoriented knot type of $K$ determines the isotopy class of $F$.

\medskip
\noindent
\textbf{Case 4:} $\operatorname{Ch}(F)=\{\emptyset,\{1,1\}\}$.

Suppose that $F$ and $F'$ have $O$-presentations $O_{\phi_0;K_1,K_2}$ and $O_{\phi_0;L_1,L_2}$, respectively. By the same argument as in Case~3, if $F$ and $F'$ are ambiently isotopic, then $\{K_1,K_2\}=\{L_1,L_2\}$ as unordered pairs of unoriented knot types.

Conversely, realize $\phi_0$ as two disjoint congruent circles joined by a straight edge along their line of centers. A half-turn of either circle about this line reverses its orientation while fixing the other circle and the joining edge pointwise. A rotation of the entire graph through $180^\circ$ in its plane about the midpoint of the joining edge interchanges the two circles. Hence the unordered pair of unoriented knot types determines the isotopy class of $F$.

\medskip
\noindent
\textbf{Case 5:} $\operatorname{Ch}(F)=\{\{1\},\{1\}\}$.

Suppose that $F$ and $F'$ have $O$-presentations $O_{\theta_0\#_I K';K}$ and $O_{\theta_0\#_I L';L}$, respectively. Removing the characteristic compression bodies on both sides of $F$ yields $E(K)$ and $E(K')$. As in Case~3, an ambient isotopy between $F$ and $F'$ implies that $\{K,K'\}=\{L,L'\}$ as unordered pairs of unoriented knot types.

Conversely, in the $O$-presentation $O_{\theta_0\#_I K';K}$, let $U$ denote the $O$-part of $\theta_0$. As in Case~3, we can reverse the orientation of $U$ while fixing the local knot $K'$ on the arc part $I$ and keeping the orientation of $K$ unchanged. By our orientation convention, $O_{\theta_0\#_I K';K}$ and $O_{\theta_0\#_I K';\overline{K}}$ represent ambiently isotopic surfaces.

Moreover, $F$ can be viewed as a sphere $S$ with two tubes attached on opposite sides, one knotted according to $K$ and the other according to $K'$. By interchanging the inside and outside of $S$ via an ambient isotopy of $S^3$, we see that $O_{\theta_0\#_I K';K}$ and $O_{\theta_0\#_I K;K'}$ represent ambiently isotopic surfaces. Applying the preceding argument to the latter presentation, we can also reverse the orientation of $K'$ independently. Hence the unordered pair of unoriented knot types determines the isotopy class of $F$.

\medskip
\noindent
\textbf{Cases 6 and 7:} $\operatorname{Ch}(F)=\{\{1\},\{2\}\}$ or $\{\{1,1\},\{2\}\}$.

Let $F$ and $F'$ be given by irreducible $O$-presentations.
Suppose that there exists an ambient isotopy $h_t$ of $S^3$
such that $h_1(F)=F'$. Applying $h_1$ to the entire knotting
construction of $F$, together with the orientations and
labels, yields an $O$-presentation of $F'$ with an equivalent
$O$-spatial graph and the same oriented knot types.
Thus, by the uniqueness assertions in Theorems~\ref{thm:unsplittable class} and~\ref{thm:splittable class},
the given $O$-presentations are $\Delta$-equivalent in Case~6
and agree up to symmetry in Case~7.

Conversely, in Case~6, it suffices to show that a single
$\Delta$-move preserves the ambient isotopy class of the
represented surface for any fixed oriented knot $K$.
Write $N(\theta_U)=W\cup H$, where $W$ is a tubular
neighborhood of $U$ containing $N(U)$ in its interior
and $H$ is a $1$-handle along the arc part.
Let $P\subset\partial W$ be a disk containing the two
attaching disks of $H$ in its interior. A half-twist of
$P$ interchanging these two disks induces a $\Delta$-move
on the corresponding $O$-theta graph. Extending this
motion over a small bicollar of $P$ gives an ambient
isotopy $H_t$ carrying $N(\theta_U)$ onto $N(\theta'_U)$
while fixing $N(U)$ pointwise.

Let $j:E(U)\to N(K)$ be the homeomorphism induced by the $K$-type
knotting operation. Since $H_t$ fixes $N(U)$ pointwise,
the isotopy $j\circ H_t|_{E(U)}\circ j^{-1}$ of $N(K)$
fixes its boundary pointwise and therefore extends by
the identity over $E(K)$. Thus the two represented
surfaces are ambiently isotopic.

In Case~7, suppose that the two $O$-handcuff presentations
agree up to symmetry. Since the two knotting operations
can be performed in disjoint balls, interchanging the
two pairs $(U_1,K_1)$ and $(U_2,K_2)$ does not change
the represented surface. Interchanging the pairs if necessary, we
obtain two equivalent $O$-handcuff graphs,
and the knots assigned to corresponding loops are
isotopic as oriented knots. Hence $F$ and $F'$ are
ambiently isotopic by Lemma~\ref{lem:equivalent-O-graphs}.

This completes the proof of the Main Theorem.
\end{proof}

\bibliographystyle{alpha}
\bibliography{sample}

@article {MRMinKnotted,
    AUTHOR = {Ozawa, Makoto and Tsutsumi, Yukihiro},
     TITLE = {Minimally knotted spatial graphs are totally knotted},
   JOURNAL = {Tokyo J. Math.},
  FJOURNAL = {Tokyo Journal of Mathematics},
    VOLUME = {26},
      YEAR = {2003},
    NUMBER = {2},
     PAGES = {413--421},
      ISSN = {0387-3870},
   MRCLASS = {57M25 (57M15 57N10)},
  MRNUMBER = {2020794},
MRREVIEWER = {Kouki\ Taniyama},
       DOI = {10.3836/tjm/1244208599},
       URL = {https://doi.org/10.3836/tjm/1244208599},
}

@article{1975OSuzukiPrime,
  title={On surfaces in 3-sphere: Prime decompositions},
  author={Suzuki, Shin'ichi},
  journal={Hokkaido Mathematical Journal},
  volume={4},
  number={2},
  year={1975},
  pages={179--195},
  doi={10.14492/hokmj/1381758758},
  url={https://doi.org/10.14492/hokmj/1381758758}
}

@article{1974SuzukiComplexity,
  title={On a complexity of a surface in 3-sphere},
  author={Suzuki, Shin'ichi},
  journal={Osaka Journal of Mathematics},
  volume={11},
  number={1},
  pages={113--127},
  year={1974},
}

@article{Baroni2023ClassificationOG,
  title={Classification of genus-two surfaces in {$S^3$}},
  author={Filippo Baroni},
  journal={Algebraic \& Geometric Topology},
  volume={25},
  number={8},
  pages={4719--4785},
  year={2025},
  doi={10.2140/agt.2025.25.4719},
  url={https://doi.org/10.2140/agt.2025.25.4719}
}

@article{Kurihara2020Quan,
  title={On invariants of surfaces in the 3-sphere},
  author={Hiroaki Kurihara},
  journal={Journal of Knot Theory and Its Ramifications},
  year={2023},
  url={https://doi.org/10.1142/S0218216523500463},
  volume={32},
  number={6},
  pages={2350046},
  doi={10.1142/S0218216523500463}
}

@article{BPW21,
  author  = {Bellettini, Giovanni and Paolini, Maurizio
             and Wang, Yi-Sheng},
  title   = {A complete invariant for closed surfaces
             in the three-sphere},
  journal = {Journal of Knot Theory and Its Ramifications},
  volume  = {30},
  number  = {6},
  pages   = {2150044},
  year    = {2021},
  doi     = {10.1142/S0218216521500449}
}

@article{Bonahon1983CobordismOA,
  title={Cobordism of automorphisms of surfaces},
  author={Francis Bonahon},
  journal={Annales scientifiques de l'{\'E}cole Normale Sup{\'e}rieure},
  year={1983},
  volume={16},
  pages={237--270},
  url={https://doi.org/10.24033/asens.1448},
  series={4},
  number={2},
  doi={10.24033/asens.1448}
}

@article{Waldhausen1968HeegaardZerlegungenD3,
  title={Heegaard-{Z}erlegungen der 3-{S}ph{\"a}re},
  author={Friedhelm Waldhausen},
  journal={Topology},
  year={1968},
  volume={7},
  pages={195--203},
  url={https://doi.org/10.1016/0040-9383(68)90027-X},
  doi={10.1016/0040-9383(68)90027-X}
}

@article{Kauffman1993InvariantsOT,
  title={Invariants of theta-curves and other graphs in 3-space},
  author={Louis Kauffman and Jonathan Simon and Keith Wolcott and Peiyi Zhao},
  journal={Topology and its Applications},
  year={1993},
  volume={49},
  pages={193--216},
  url={https://doi.org/10.1016/0166-8641(93)90110-Y},
  number={3},
  doi={10.1016/0166-8641(93)90110-Y}
}

@incollection {Moriuchi,
    AUTHOR = {Moriuchi, Hiromasa},
     TITLE = {A table of {$\theta$}-curves and handcuff graphs with up to
              seven crossings},
 BOOKTITLE = {Noncommutativity and singularities},
    SERIES = {Adv. Stud. Pure Math.},
    VOLUME = {55},
     PAGES = {281--290},
 PUBLISHER = {Math. Soc. Japan, Tokyo},
      YEAR = {2009},
      ISBN = {978-4-931469-54-9},
   MRCLASS = {57M15 (57M25)},
  MRNUMBER = {2463504},
MRREVIEWER = {Marko\ Kranjc},
       DOI = {10.2969/aspm/05510281},
       URL = {https://doi.org/10.2969/aspm/05510281},
}

@article{Huh2002CURVEPA,
  title={$\theta$-CURVE POLYNOMIALS AND FINITE-TYPE INVARIANTS},
  author={Youngsik Huh and Gyo Taek Jin},
  journal={Journal of Knot Theory and Its Ramifications},
  year={2002},
  volume={11},
  pages={555--564},
  url={https://doi.org/10.1142/S0218216502001822},
  number={4},
  doi={10.1142/S0218216502001822}
}

@article{Kanenobu1997VassilievtypeIO,
  title={Vassiliev-type Invariants of a Theta-curve},
  author={Taizo Kanenobu},
  journal={Journal of Knot Theory and Its Ramifications},
  year={1997},
  volume={6},
  pages={455--477},
  url={https://doi.org/10.1142/S0218216597000303},
  number={4},
  doi={10.1142/S0218216597000303}
}
\bigskip
\begingroup
\small
\setlength{\parindent}{1.5em}

\textsc{School of Mathematical Sciences, Key Laboratory of MEA
(Ministry of Education) \& Shanghai Key Laboratory of PMMP,
East China Normal University, Shanghai 200241, China}

\smallskip

\textit{Email address:} \texttt{52280155010@stu.ecnu.edu.cn}

\medskip

\textsc{School of Mathematical Sciences, Key Laboratory of MEA
(Ministry of Education) \& Shanghai Key Laboratory of PMMP,
East China Normal University, Shanghai 200241, China}

\smallskip

\textit{Email address:} \texttt{chao\_wang\_1987@126.com}

\medskip

\textsc{School of Mathematical Sciences, Key Laboratory of MEA
(Ministry of Education) \& Shanghai Key Laboratory of PMMP,
East China Normal University, Shanghai 200241, China}

\smallskip

\textit{Email address:} \texttt{52285500010@stu.ecnu.edu.cn}

\par
\endgroup
\end{document}